\documentclass[11pt,reqno]{amsart}
\usepackage[letterpaper,left=1in,right=1in,top=.85in,bottom=.85in]{geometry}
\usepackage{amsmath,amssymb,mathtools,microtype}
\usepackage[hidelinks,bookmarksnumbered]{hyperref}
\hypersetup{pdftitle={Connes-Stormer Bernoulli shifts of  same entropy are isomorphic},pdfauthor={Remus Nicoara and Sorin Popa},pdfsubject={Classification of finite-base Connes-Stormer Bernoulli shifts}}
\newtheorem{theorem}{Theorem}[section]
\newtheorem{lemma}[theorem]{Lemma}
\newtheorem{proposition}[theorem]{Proposition}
\newtheorem{corollary}[theorem]{Corollary}
\theoremstyle{definition}

\newcommand{\Z}{\mathbb Z}
\newcommand{\Q}{\mathbb Q}
\newcommand{\Rr}{\mathcal R}
\newcommand{\Psys}{\mathsf P}
\newcommand{\U}{\mathsf U}

\newcommand{\E}{\mathbb E}
\newcommand{\Prob}{\mathbb P}
\title[Connes--St{\o}rmer shifts]{Connes--St{\o}rmer Bernoulli shifts of same entropy \\ are isomorphic}
\author{Remus Nicoara}
\address{Department of Mathematics, University of Tennessee, Knoxville, Tennessee, USA}
\author{Sorin Popa}
\address{Department of Mathematics, University of California, Los Angeles, California, USA}

\newcommand{\N}{\mathbb N}
\newcommand{\Usys}{\mathsf U}
\newcommand{\sym}{E_{\rm sym}}
\newcommand{\fin}{\simeq_{\rm fin}}
 
\begin{document}
\begin{abstract}
We prove that the Connes--St{\o}rmer Bernoulli shifts of the hyperfinite II$_1$ factor are classified up to conjugacy by their Connes-St{\o}rmer entropy.
The conjugacy can be chosen to carry the canonical Cartan subalgebra of one shift onto that of the other. 
Equivalently, two classical Bernoulli shifts with finite bases of equal entropy admit a 
conjugacy/isomorphism that also identifies their equal-product equivalence relations on finite changes of coordinates. Moreover, the isomorphism can be taken finitary. 
This solves a long standing open problem on the classification of symmetries of the hyperfinite II$_1$ factor, while also 
strengthening Ornstein's celebrated isomorphism theorem and its   
finitary refinement by Keane and Smorodinsky.
We in fact obtain two significant generalizations of this result, classifying Markov shifts and respectively actions of amenable groups by Connes-St{\o}rmer Bernoulli shifts, by their entropy.
\end{abstract}
\maketitle
\vspace{-26pt}

\section{Introduction}\label{sec:intro}

For a positive probability vector \(p=(p_a)_{a\in A}\) on a finite alphabet $A$ 
with at least two letters, put \(X_p=A^\Z\), \(\mu_p=p^\Z\), and \((S_px)_i=x_{i+1}\). The Connes--St{\o}rmer relation \(\Rr_p\) is given by
\[
 x\mathrel{\Rr_p}x'
 \quad\Longleftrightarrow\quad
 \exists\text{ finite interval } I\subset\Z:\quad
 x_{I^c}=x'_{I^c},\qquad
 \prod_{i\in I}p_{x_i}=\prod_{i\in I}p_{x'_i}.
\]
Thus, if one views $p_a$ as the ``weight'' of the letter $a$,  then two points $x, x'\in X_p$ are $\mathcal R_p$-equivalent if they 
coincide outside a finite subset of $\Z$ and have the same ``overall weight'' on the set where they differ. This equivalence relation is easily seen to be measure preserving, hyperfinite and ergodic. 

Write \(D_p=L^\infty(X_p,\mu_p)\), \(R_p=L(\Rr_p)\) for the II$_1$ factor associated with the equivalence relation $\mathcal R_p$  \cite{FM}, 
and \(\theta_p\) for the automorphism of $R_p$ induced by \(S_p\). Since $\mathcal R_p$ is hyperfinite, 
 \(R_p\) is isomorphic to the hyperfinite \(\mathrm{II}_1\) factor $R$, with  $D_p \subset R_p$ its  Cartan subalgebra (\cite{FM}, \cite{CFW}). 
Thus, after identifying $R_p\simeq R$, we may regard
$D_p$ and $\theta_p$ as a Cartan subalgebra and an automorphism of $R$.

In a seminal 1975 paper \cite{CS}, Connes and St{\o}rmer introduced a notion of entropy for an automorphism $\theta$ on a 
tracial von Neumann algebra $M$ (viewed as  a ``non-commutative probability space''),  
denoted here $h_{\rm CS}(\theta)$.  They also defined  
the above automorphisms of the hyperfinite II$_1$ factor  $R$, called hereafter {\it Connes-St{\o}rmer Bernoulli shifts},  and proved that 
$h_{\rm CS}(\theta_p)=H(p):=-\sum_a p_a\log p_a$ \cite[Th.~4, p.~303]{CS}. 
It remained an open problem whether the Connes-St{\o}rmer entropy
is a complete invariant for such automorphisms (see \cite{Popa} for a full discussion of this problem),
that is, whether $H(p)=H(q)$ implies that there exists $\sigma\colon R_p\simeq R_q$ such that $\sigma\theta_p=\theta_q\sigma$. 

By the above description of $\theta_p, \theta_q$, in order to obtain such $\sigma$ 
it is  sufficient to prove a strengthened version of Ornstein's classical isomorphism theorem \cite{Ornstein},  in which 
the shift conjugacy  $(S_p, X_p) \simeq (S_q, X_q)$  takes \(\Rr_p\) onto \(\Rr_q\) (see e.g. \cite{Popa}). 

Our main result establishes the existence of such an isomorphism. In fact, in addition to intertwining the equivalence relations $\mathcal R_p, \mathcal R_q$, 
the isomorphism we construct is also finitary  in the sense of \cite{KS}, so our result strengthens 
the Keane--Smorodinsky theorem in \cite{KS} as well. 

\begin{theorem}[]\label{th:main}
For finite probability vectors \(p,q\) with at least two positive entries each, the following conditions are equivalent.
\begin{enumerate}
\item \(H(p)=H(q)\).
\item There is a finitary measure-space isomorphism \(F:X_p\to X_q\) such that \(F S_p=S_q F\) and \((F\times F)(\Rr_p)=\Rr_q\) on invariant conull sets.
\item There is an automorphism of  $R$ that conjugates \(\theta_p\), \(\theta_q\) 
and takes \(D_p\) onto \(D_q\). 
\item \(\theta_p\) and \(\theta_q\) are conjugate automorphisms of the hyperfinite \(\mathrm{II}_1\) factor $R$.
\end{enumerate} 
\end{theorem}
The implications $(2)\Rightarrow(3)\Rightarrow(4)$ are obvious and Connes and 
St{\o}rmer proved (4)\(\Rightarrow\)(1). We outline below the ideas behind the proof of (1)\(\Rightarrow\)(2).

Write \(\Psys(p)=(X_p,\mu_p,S_p,\Rr_p)\) and \(\U_n=\Psys(u_n)\), where \(u_n=(1/n,\ldots,1/n)\) on \(n\) letters. An isomorphism of such systems intertwines their transformations and carries one equivalence relation onto the other. Direct products carry the product measure, diagonal action, and product relation. \(\Psys(p)^n\) denotes the direct product of \(n\) copies. A finite permutation of coordinates always preserves \(\Rr_p\). Write \(E_{\rm sym}(p)\) for the relation generated by these permutations.

We write $\fin$ when such an isomorphism is finitary in both directions. 
Recall in this respect that a shift-equivariant map is \emph{finitary} if, on a conull domain, its output at zero is determined by a finite input interval depending on the input.  A finitary isomorphism requires this property in both directions (see \cite{KS}). It is important to notice that a finitary isomorphism between the Bernoulli shifts $S_p, S_q$ doesn't necessarily  carry the relations $\sym(p), \sym(q)$ (respectively $\mathcal R_p, \mathcal R_q$) one onto the other. By Corollary~\ref{cor:product}, condition (2) of Theorem~\ref{th:main} is equivalent to the existence of a finitary conjugacy of $S_p$ and $S_q$ carrying $\sym(p)$ onto $\sym(q)$; see the end of Section~\ref{sec:descent}.

\subsection*{Sketch of proof of \texorpdfstring{$(1)\Rightarrow(2)$}{(1) implies (2)}}
The construction has three parts. First, Section~\ref{sec:lattice} shows that finitely many integer constraints on substitutions of equal weight can be imposed by a finitary probability-space isomorphism commuting with translation. Taking the constraints to be the individual letter counts identifies $\Rr_p$ with the finite-permutation relation $\sym(p)$. The same lemma identifies the system for a product alphabet with the product of the two corresponding systems.

Second, Section~\ref{sec:stabilized} proves the classification after adjoining a uniform four-letter row and the dyadic odometer with its equality relation. A single uniform row supplies a sequence of independent geometric variables. Equal-weight words are put into packets with common uniform ranks. We alternate two operations: ranks with partial-word templates give permanent finite certificates for the original coordinates, while binary packets, following Elias's procedure \cite{Elias}, absorb outstanding finite edits. Sparse integer corrections make the relations exact at every stage. The finite certificates recover every intermediate residual from the later extracted layers; eventual absorption gives the relation identity in the forward direction, and recovery from the extracted tail gives the inverse direction.

Third, Section~\ref{sec:odometer} replaces the odometer by a binary clock, leaving just the auxiliary four-letter row. Section~\ref{sec:descent} removes that row by first passing to sufficiently large product powers and then using a synchronized coding with two consecutive block lengths. Every step has a finite-window inverse. This proves the finitary form directly, without a separate measurable construction.

In  Section~\ref{sec:von-neumann} we reformulate the main steps of the proof in the von Neumann algebra framework, 
 in terms of Cartan subalgebras and automorphisms of the hyperfinite II$_1$ factor.
 
 In Section~\ref{sec:markov} we show that the classification extends to the automorphisms of $R$ associated with finite mixing Markov shifts of positive entropy, each of which is conjugate to a Connes-St{\o}rmer Bernoulli shift of the same entropy. In Section~\ref{sec:amenable} we generalize our finitary conjugacy theorem from actions of $\Z$ (i.e., single Connes-St{\o}rmer shifts) to actions of countable amenable groups by Connes-St{\o}rmer Bernoulli shifts.

\subsection*{Related work} A striking result of Connes in \cite{ConnesAut} shows that any two aperiodic outer automorphisms of the hyperfinite II$_1$ factor $R$ are conjugate by an automorphism of $R$, modulo 
a perturbation by an inner automorphism $\operatorname{Ad}u$, where the unitary $u\in R$ can be chosen with $\|u-1\|_2$ arbitrarily small. 
Quasthoff studied restricted noncommutative Bernoulli shifts \cite{Quas}. Petersen and Schmidt studied ergodicity of finite-permutation relations and cocycle-defined subrelations for Gibbs measures \cite{PS}. Schmidt identified invariant sigma fields arising from products of stationary random variables \cite{SchTail}, while the isomorphism in Lemma~\ref{lem:charges} additionally intertwines translation and the full relations. 
For a fixed countable group $G$ containing an infinite normal subgroup $H$ such that $(G,H)$ has relative property~(T), Popa proved that the multiplicative subgroup of $\mathbb R_{>0}$ generated by the ratios of the base weights is an outer-conjugacy invariant of Connes--St{\o}rmer Bernoulli $G$-actions \cite[Th.~0.1, Cor.~0.2]{PopaRigidity}. Related conjugacy rigidity holds when $G$ is a product of two infinite groups, at least one nonamenable, by the spectral-gap methods of \cite{PopaSpectralGap}; see also the discussion in \cite{Popa} and \cite{VV}. But one cannot in general induce the isomorphism of Theorem~\ref{th:main} from a subgroup $\mathbb Z\subset G$ to $G$ by applying it on each coset of $\mathbb Z$: a change of weight on one coset can cancel a change on another, so the product of weights relation need not be preserved. 
The insertion of an intermediate probability vector in Section~\ref{sec:descent} is related to Seward's prescribed-word construction \cite[Lem.~2.5]{Seward}. Keane and Smorodinsky proved in \cite{KS} 
that any two finite-base Bernoulli shifts of the same entropy are finitarily conjugate. Schmidt showed in \cite{SchFinitary} that a finitary isomorphism with coding lengths
in both directions having finite expectation forces the two base vectors to agree up to a
permutation. Hamachi and Keane introduced classically consistent finitary codes for noncommutative Bernoulli schemes and used them to obtain equivariant embeddings between uniform shifts \cite[\S2, Th.~6]{HK}. Ornstein and Weiss \cite{OW87} extended Ornstein's theorem \cite{Ornstein} to countably infinite amenable groups. Bowen \cite{Bowen} and then Seward \cite{Seward} extended this to arbitrary infinite countable groups $\Gamma$: two $\Gamma$-Bernoulli shifts of the same entropy are isomorphic. For finite bases, Seward's isomorphism is moreover finitary \cite[Th.~4.3]{Seward}.
Meyerovitch and Spinka extended the classical finitary isomorphism theorem to countable-valued iid processes \cite{MS}. 
Harvey and Peres proved that finite square-root moment of the coding length forces equality of the informational variances \cite{HP}; in particular, such a moment bound is impossible between a uniform and a nonuniform base of the same entropy.

\subsection*{About the proofs and the role of AI} The key idea behind our approach has been to exploit the large commutant 
of a classical Bernoulli shift $(S_p, X_p)$ to transform the original ``equal-product-of-weights'' equivalence relation $\mathcal R_p$ into the much simpler 
sub-equivalence relation given by finite permutations of coordinates $E_{\rm sym}(p)$, somewhat in the spirit of deformation-rigidity theory and considerations in (\cite{PopaRigidity}). 
Once we were able to prove this (cf. Corollary~\ref{cor:product}),   
with assistance from OpenAI's ChatGPT, we developed the proof around the idea of ``stabilizing'' the two shifts of equal entropy $S_p, S_q$ with a model action, in order to 
allow more room for the construction of a conjugacy that's compatible with $E_{\rm sym}(p)$, a strategy that's quite common in non-commutative ergodic theory, going back to \cite{ConnesAut}. 
This led us to the stabilized construction in Theorem~\ref{th:stabilized}, the proof of which benefitted again from OpenAI's ChatGPT assistance. While quite technical, the last stages of the proof of Theorem~\ref{th:main} (Sections~\ref{sec:odometer} and~\ref{sec:descent}), and the subsequent finitary refinement, were developed through a series of back-and-forth exchanges with ChatGPT. This was an extended dialogue, involving many iterations, returns to earlier steps, and alternative proof strategies requested by the authors, including the crucial idea of  the passage to sufficiently large product powers.  The combined argument was then revised using separate AI referee reports. 

For the generalization to Markov shifts, the authors suggested adapting
the arguments of Sections~\ref{sec:lattice}--\ref{sec:descent}.
Through further exchanges with ChatGPT, we found a way to dispense
with the auxiliary odometer by cutting the Markov chain into independent
blocks between successive visits to a fixed state. This allowed us to
adapt the Bernoulli proof to blocks of different lengths while preserving
the original one-step shift.

For the generalization to countably infinite amenable groups, the
authors suggested using the conjugacy already obtained for $\mathbb Z$
and eliminating the auxiliary random ordering of the group much as we
had removed the odometer.

\section{Finite substitutions and integer constraints}\label{sec:lattice}
All probability spaces are standard, and logarithms are natural unless a base is displayed. Zero-probability letters are discarded; a one-point law is used only to denote a trivial auxiliary system. Relations are considered on invariant conull Borel sets. Each relation has a countable generating family of probability-preserving partial Borel isomorphisms, so a null set remains null after relation saturation and translation. When several spaces and isomorphisms are involved, use their disjoint union and also saturate under these invertible maps and their inverses. This convention does not apply to the quotient maps below, which are treated separately. It gives compatible conull domains for relation isomorphisms.

For completeness, the relation $\Rr_p$ in the introduction is the increasing union of its finite equivalence relations supported in $[-n,n]$, hence is hyperfinite. Equal-weight cylinder substitutions preserve measure. It is ergodic because it contains all finite coordinate permutations: if $f$ is an invariant indicator and a cylinder function $g$ approximates it in $L^2$, a finite permutation moves the coordinates of $g$ to a disjoint set. The moved function also approximates $f$ and is independent of $g$. Letting the approximation error tend to zero gives $\E(f^2)=(\E f)^2$, so $f$ is constant.

For a finite list $U$, let $\nu(U)$ denote its vector of letter counts. In a tiling, the coordinate at a physical site records the containing tile label and the offset in that tile. A finitary query reads finitely many such coordinates. Composition is finitary: each of finitely many intermediate queries requires only finitely many input coordinates. The same convention applies to the finite phase residues used below.

Give a finite or countable alphabet $B$ positive weights $w_b$ of sum one and integer lengths $r_b\ge1$ with finite mean $\bar r=\sum_b w_br_b$. Its stationary iid tiling is the suspension of $w^\Z$ with law
\begin{equation}\label{eq:palm}
 \bar r^{-1}w^\Z(dx)\sum_{0\le o<r_{x_0}}\delta_o.
\end{equation}
Unit translation advances the offset $o$, moving to the next tile when the current one ends. A \emph{finite edit} of a tiling is a tiling with the same tiles at the same sites outside a finite interval. Its \emph{displacement} $z\in\Z^{(B)}=\bigoplus_B\Z$ is the new-minus-old vector of tile counts between two common boundaries on either side of that interval. Write
\[
 F_B=\{z\in\Z^{(B)}:\ \sum_b r_bz_b=0,\quad\prod_b w_b^{z_b}=1\}.
\]
For $L\le F_B$, $E(L)$ permits precisely the finite edits with displacement in $L$. It is probability preserving: a specified tile list starting at a physical boundary has probability equal to its product weight divided by $\bar r$.

\begin{lemma}[Imposing integer equations]\label{lem:charges}
Let $L\le F_B$ and let $C_1,\ldots,C_k:\Z^{(B)}\to\Z$ be homomorphisms. There is a probability-space automorphism, finitary in both directions in tile-label and offset coordinates, commuting with unit translation and carrying $E(L)$ onto $E(L\cap\bigcap_i\ker C_i)$. For finite $B$, all the relations $E(L)$ are therefore finitarily equivariantly isomorphic to $E(0)$.
\end{lemma}
\begin{proof}
It suffices to impose one equation $C$. If $C(L)=0$ there is nothing to do. Otherwise write $C(L)=d\Z$, choose $v\in L$ with $C(v)=d>0$, put $b=C/d$, and choose a prime $\ell\nmid d$. Thus $b(L)\subset\Z$, $b(v)=1$, and $d^{-1}\Z\subset\Z_\ell$, where $\Z_\ell$ denotes the ring of $\ell$-adic integers.

\emph{Selected cells.} Write $v=v_+-v_-$ with $v_\pm\ge0$ of disjoint supports. Lists with count vectors $v_+,v_-$ have equal physical length and weight. Pad both with the same tile $d_0$ at each end, obtaining $U,V$ with $\nu(U)-\nu(V)=v$. Choose $d_1\ne d_0$ and $a$ larger than both list lengths. The unbordered marker $M=d_1^ad_0$ does not occur in concatenations of $U,V$. Cells run from one occurrence of $M$ to the next. A selected cell of level $n$ is
\[
 MU^{K_n-1-t}V^t,\qquad K_n=\ell^n,\quad0\le t<K_n.
\]
Here $n\ge1$. The physical length of the cell determines $n$, and then its count vector determines $t$, since $\nu(U)\ne\nu(V)$. All other cells are called \emph{ordinary}. Retain the marker positions, selected levels and complete ordinary cells. Conditional on these data the selected coordinates $t$ are independent uniforms. Indeed, independently permuting their values in any finite collection of cells replaces equal-length, equal-weight lists and preserves the retained data. The physical boundary-cylinder formula above proves measure preservation even when the lists have different numbers of tiles, including the cell containing the origin. Every level recurs on both tails. Its cell charge, namely $b$ of its count vector, is $c_n-t$, where $c_n=b(\nu(M))+(K_n-1)b(\nu(U))$.

\emph{Two quotient maps.} At an ordinary cell copy the cell and add its charge to a phase $s\in\Z_\ell$. At a selected cell put
\begin{equation}\label{eq:reset}
 u=(s+t)\bmod K_n,\qquad s'=s+c_n-u.
\end{equation}
For $j\le n$, the outgoing phase is $c_n-t$ modulo $\ell^j$. Thus the last level at least $j$ in the past determines every phase modulo $\ell^j$. The compatible residues define the phases uniquely, and hence a map $\alpha$. Successive conditioning on the fresh uniform $t$ proves that $\alpha$ preserves probability. Given an output and a phase at one boundary, sum its charges and recover $t=u-s\pmod{K_n}$. Consequently the fibers of $\alpha$ are exactly the orbits of
\[
 t_i\longmapsto t_i+g\pmod{\ell^{n_i}},\qquad g\in\Z_\ell.
\]
For the second map let $P(i)$ be the first selected cell to the right of $i$ with strictly larger level and put
\[
 d_i=t_i-t_{P(i)}\pmod{\ell^{n_i}}.
\]
Call this map $\beta$. Conditional on the parent coordinates outside a finite set of queried vertices, its equations are a triangular bijection on the queried coordinates, solved right to left. Their differences are therefore independent uniforms. Every finite subsystem is solvable, so compactness gives a lift of every full assignment. Parent paths coalesce: if $m$ is the maximum level between two starting vertices, both paths reach the first subsequent vertex of level greater than $m$. Their common levels tend to infinity, so two lifts differ by a single $g\in\Z_\ell$. Thus $\alpha,\beta$ have the same fibers and both preserve probability and translation.

\emph{Relations.} A vertex of level $n$ has finitely many descendants: a vertex of level at least $n$ to its left prevents all earlier paths from reaching it. Vertices are identified by their physical cells. A finite change alters only finitely many parent edges, bounded by unchanged vertices on both sides with levels exceeding all altered levels. Hence $\beta$ preserves finite edits. Conversely, collect the changed vertices and changed equations and their finite descendant closure. Keep the old coordinates outside this set and solve the new equations right to left inside it. This lifts a finite output edit to a finite input edit. In both directions the count displacements differ by a multiple of $v$, so $\beta$ preserves and lifts $E(L)$.

For an $E(L)$ input edit, the two $\alpha$-phase sequences agree on the left. After the edited region their difference is an integer $A$: the output displacement differs from the input displacement by a multiple of $v$. Ordinary common cells leave $A$ unchanged; a selected common cell gives
\begin{equation}\label{eq:mart}
 A'=K_n\left\lfloor\frac{u+A}{K_n}\right\rfloor.
\end{equation}
Zero is absorbing. To justify this simultaneously for all edits, first fix the retained data, a starting boundary, and a deterministic integer $A_0$. Expose the output coordinates $u$ in order. If $\mathcal F_i$ records the previously exposed coordinates and the retained data, then $A_i$ is $\mathcal F_i$-measurable and
\[
 \E(|A_{i+1}|\mid\mathcal F_i)=|A_i|.
\]
The first subsequent cell of level at least $j$ has a fixed finite index conditional on the retained data. Its outgoing discrepancy is divisible by $\ell^j$ and has expected absolute value $|A_0|$. Hence its probability of being nonzero is at most $|A_0|\ell^{-j}$, and the probability of never reaching zero is zero. Intersect over every starting boundary and $A_0\in\Z$. This gives a conull Borel set $H$ of outputs on which every integer discrepancy is absorbed. The assertion therefore applies even to an edit chosen from the entire configuration, and to every preimage of an output in $H$. The output edit is finite, its displacement remains in $L$, and its total charge is zero.
Conversely, an $E(L\cap\ker C)$ output edit lifts by choosing the same phase on the left: zero total charge makes the phases agree again on the right, and the lifted displacement is congruent modulo $\Z v$ to the output displacement. Thus $\alpha$ sends and lifts exactly the required relations.

\emph{The isomorphism and its finite windows.} Define $\delta\beta=\alpha$. The common fibers give an equivariant probability-preserving bijection. It is Borel in both directions: prescribing phase zero at the first marker at or after zero gives a Borel section of $\alpha$, hence the inverse of $\delta$, and the Borel inverse theorem applies. Let $S$ be the recurrent cell space, on which both quotient maps are onto. Let $D$ be obtained from $S$ by removing $S\setminus\delta^{-1}(H)$ together with every point reachable from that set by a finite sequence of $E(L)$-moves and integer translations. Then $D$ is an invariant conull Borel set: the removed set is a countable union of images of a null set under probability-preserving partial isomorphisms. A related pair in $D$ lifts under $\beta$ to an $E(L)$-pair; its $\alpha$-image lies in $E(L\cap\ker C)$ by the output-universal absorption just proved. Conversely, a target edit from a point of $\delta(D)$ lifts under $\alpha$ to an $E(L)$-edit. Applying $\beta$ places the other endpoint in $D$, proving that $\delta(D)$ is target-relation invariant and that both relation inclusions hold. No generic representative of an uncountable fiber is chosen.

To compute a selected output coordinate of level $n$, find a past reset of level at least $n$. Lift the finitely many intervening differences, including the requested vertex, along their parent paths to a common ancestor and choose any value there. Propagate the phase modulo $\ell^n$: a cell of level at least $n$ resets that residue, and a lower-level selected cell uses \eqref{eq:reset}. A different ancestor value changes only the common gauge, which cancels in $\alpha$. This is a finite computation of $\delta$. In the inverse direction, if $Q_h$ is the output charge of cell $h$,
\[
 d_i=u_i-u_{P(i)}+\sum_{h=i}^{P(i)-1}Q_h\pmod{K_{n_i}}.
\]
This too uses finitely many cells. The marker searches are finite almost surely. The entire argument uses only finitely supported displacements and finite cells, so it applies unchanged to countable $B$; no charge moment bound is needed. Compose for finitely many equations. For finite $B$, impose all letter counts to obtain $E(0)$.
\end{proof}

\begin{corollary}\label{cor:product}
For finite bases \(a,b,p\),
\begin{equation}\label{eq:product}
 \Psys(a\otimes b)\fin\Psys(a)\times\Psys(b),
\end{equation}
and
\begin{equation}\label{eq:permutation}
 \Psys(p)\fin(X_p,\mu_p,S_p,E_{\rm sym}(p)).
\end{equation}
\end{corollary}
\begin{proof}
On the joint alphabet \(A\times B\), impose separately equality of the
products of the \(a\)-weights and of the \(b\)-weights. These are finitely
many integer equations: a group generated by finitely many positive
real numbers is a finitely generated torsion-free abelian group, so
choose a basis and equate its integer exponents. The restricted relation
is exactly \(\Rr_a\times\Rr_b\). Apply Lemma~\ref{lem:charges}.
For \eqref{eq:permutation}, impose equality of the count of each letter.
Two finite words have the same count vector if and only if one is a
permutation of the other.
\end{proof}

\smallskip\noindent\textit{Centralizers and earlier work.}
For a unit-length Bernoulli row, the automorphism in Lemma~\ref{lem:charges} belongs to the measure-preserving centralizer
\[
 C(S_p)=\{F\in\operatorname{Aut}(X_p,\mu_p):FS_p=S_pF\}.
\]
The structure of Bernoulli centralizers has a substantial history. Rudolph proved that the second centralizer of a Bernoulli shift consists precisely of its powers \cite{RudolphCentralizer}. Marker constructions for shift-commuting homeomorphisms are studied in \cite[\S2]{BLR}; those maps are continuous block codes, whereas the selected-cell construction here uses almost surely finite searches and equal-weight substitutions. For the relations themselves, \cite{PS} studies cocycle-defined subrelations and finite permutations, and \cite{SchTail} identifies tail fields defined by products of stationary random variables. These provide background for the setting, rather than the specific conclusion of Lemma~\ref{lem:charges}. The equivariant isomorphism imposing the prescribed integer equations is supplied by the two quotient maps and the integer-discrepancy argument proved above.
\smallskip

\begin{lemma}[Matching ordered positions]\label{lem:match}
At each site of \(\Z\), fix a finite ordered list of openings
and closings, represented by steps $+1$ and $-1$. Match each opening to the closing at the first return to
the height just before that opening in the expanded walk. For a stationary
ergodic process of lists with finite mean lengths, all positions are
matched if the two intensities agree; every closing is matched if
openings have larger intensity. If finitely many lists are changed
without changing their total increment, only finitely many pairs and
unmatched positions change. This last assertion is deterministic. When all slots are matched, each partner is found by a finite search.
\end{lemma}
\begin{proof}
An unmatched opening cannot precede an unmatched closing: a walk
starting with that opening must return to its initial height before
or at that closing, or else the closing itself has an earlier matching
opening. If both types of unmatched positions had positive intensity,
ergodicity would give such an ordered pair, a contradiction. The
intensities of matched openings and matched closings are equal: sum
the probability of a matched pair over its integer displacement and
use stationarity. Subtracting from the original intensities proves
both matching assertions. Intensity zero means absence of unmatched
positions almost surely, by a countable union over the sites.

For the last assertion, choose the height functions to agree on both
tails. A changed pair either has an endpoint in the edited interval,
or crosses that interval at a height attained there by one of the two
walks (including the adjacent unit levels). There are finitely many
such heights. In either walk, at most one first-return pair at a fixed
height crosses a specified boundary: two such pairs would force a
return before the first pair ended. Thus only finitely many exterior
pairs change. The same argument covers positions whose matched status
changes.
\end{proof}

\subsection{Typed arrays and sparse corrections}\label{sec:sparse}

Put $W=\Z_2$, the group of $2$-adic integers, with Haar probability, translation by one, and the equality relation. We discard the null orbit $\Z\subset\Z_2$, so every $2$-adic valuation $v_2(w+i)$ is finite. A typed array over $W$ has finitely many types $t$. Its slots of type $t$ are prescribed by $w\in W$, are locally finite, have positive finite intensity $\lambda_t$, and are recognizable using finitely many phase digits almost surely. Conditional on $w$, all slots carry independent labels, with a positive countable probability law $r_t$ of finite entropy on the slots of type $t$. Types of zero intensity are omitted. Physical translation is accompanied by $w\mapsto w+1$. When needed, we put the array in the canonical form with $D_{\lambda_t}(w+i)$ slots of type $t$ at site $i$, where
\[
 D_\lambda(w)=\lfloor\lambda\rfloor+
 1_{\{V(w)<\lambda-\lfloor\lambda\rfloor\}},\qquad
 V(w)=\sum_{j\ge0}2^{-j-1}\operatorname{bit}_j(w).
\]
The variable $V(w)$ is uniform on $[0,1]$, so the mean slot count is $\lambda$. Comparing $V(w)$ with the displayed threshold uses finitely many digits off a null set. Any $2^m$ consecutive sites contain each residue modulo $2^m$ exactly once, and hence one value in each dyadic interval of length $2^{-m}$ under $V$. At most one such interval meets the threshold, proving the slot-count discrepancy bound of one. 

Let
\[
 G=\bigoplus_{t,b\in\operatorname{supp}(r_t)}\Z e_{t,b}.
\]
The displacement of a finite edit is its new-minus-old label-count vector $z\in G$. It has zero sum within each type. We attach to the array a subgroup $L$ of $G$ contained in
\[
 \{z:\ \textstyle\sum_b z_{t,b}=0\ (\text{all }t),\quad
 \prod_{t,b}r_t(b)^{z_{t,b}}=1\}.
\]
The relation $E(L)$ fixes the phase and permits precisely the finite edits of displacement in $L$. It is countable and probability preserving: specify finitely many physical slots and their old and new labels, and use equality of the conditional cylinder products given $W$. These countably many partial substitutions generate it. No saturation assumption on $L$ is needed. We call $h=\sum_t\lambda_t H(r_t)$ its entropy density.

Here a finitary map over $W$ means that each requested label, or finite number of phase digits, is determined by a finite physical window and finitely many phase digits. For a countable collection of layers, each such request also specifies the layer. No assertion about determining an entire infinite tuple in a single query is necessary.

\begin{lemma}[Relocation of slots]\label{lem:relocate}
Arrays of the same type intensities can be put in bijection type by type using ordered matching. This is a finitary change of coordinates over $W$ preserving label-count displacements. More generally, suppose the ordered source-slot lists of each type are finitarily recognizable from a retained random row and finite phase residues, the destination lists are finitarily recognizable from $W$ alone, and conditional on the retained row and $W$ the source labels are independent with laws $r_t$. If the lists are stationary ergodic with equal finite intensities, relocation gives independent labels of these laws conditional on $W$, independent of the retained row conditional on $W$. If an edit changes only finitely many source lists and preserves the total number of slots of every type, only finitely many matching pairs change.
\end{lemma}
\begin{proof}
Use Lemma~\ref{lem:match} for each type, with source slots as openings and destinations as closings. Both partners are found by a finite search through finitely recognizable lists. A bijection of slots that depends only on the retained row and phase preserves the specified conditional product laws. When lists change finitely with zero total increment, the matching lemma gives the stated stability. In comparing two finite edits after such a relocation, restrict to the finite collection of changed pairs and changed labels: the new-minus-old type-label counts computed at either end of the matching are identical. This proves the displacement assertion in both directions.

For clarity, the phase-array systems used here are ergodic. Functions depending on finitely many physical slots are conditionally independent of sufficiently distant translates given the phase. Approximation by these functions shows that an invariant function of conditional mean zero has zero $L^2$ norm. Its conditional mean, if invariant, is constant by ergodicity of $W$. All lists below are factors of these systems. Thus the ergodicity hypothesis in ordered matching is met, including for lists depending on independent flag rows.
\end{proof}

\begin{lemma}[Sparse relative correction]\label{lem:sparse}
Let $C:G\to\Z$ be a homomorphism and $L$ a subgroup as above. If $C(L)=0$, use the identity. Otherwise write $C(L)=d\Z$, $d>0$, and choose $v\in L$ with $C(v)=d$. Given $\eta>0$, there is a measure-preserving finitary isomorphism $\Delta$ over $W$ from $E(L)$ onto $E(L\cap\ker C)$ such that:
\begin{enumerate}
\item $\Delta$ and its inverse leave all slots outside a reserved set of intensity less than $\eta$ unchanged. Membership in this set is finitarily recognizable from $W$ alone.
\item The displacement $z\in L$ of a related pair becomes $z-(C(z)/d)v$.
\item A one-slot edit outside the reserved set with displacement in $L\cap\ker C$ remains precisely the same one-slot edit.
\end{enumerate}
The construction can be composed for finitely many equations, with the sum of the reserved intensities as a bound for the union.
\end{lemma}

\begin{proof}
Use the normalization $b=C/d$, a prime $\ell\nmid d$, and $v$ as in Lemma~\ref{lem:charges}. Choose finite lists $U,V$ with the same type pattern, equal weight, and count difference $v$; this is possible since $v$ has finite support and zero count sum within each type. Put $K_n=\ell^n$. Reserve potential cells, each with the type pattern of $K_n-1$ copies of $U$, at sites with $v_2(w+i)=k_n$. If $m_t$ is the number of type-$t$ slots in $U$, their reserved intensity is $\sum_n2^{-k_n-1}(K_n-1)m_t$. Choose strictly increasing $k_n$ so that the sum over types is less than $\eta$ and each type uses strictly less than its available intensity. Add ordinary single-slot destinations of the remaining intensities and use Lemma~\ref{lem:relocate} to relocate the labels. The preimages of all potential-cell slots are the reserve. This set and its complement are recognizable by finite phase and matching searches.

A potential cell of level $n$ is selected when it is $U^{K_n-1-t}V^t$, $0\le t<K_n$. Conditional on the selected positions, levels and ordinary cells, the $t$'s are independent uniforms. Every level recurs on both tails by independent positive-probability trials conditional on $W$. Its charge is $c_n-t$, where $c_n=(K_n-1)b(\nu(U))$.

The quotient proof of Lemma~\ref{lem:charges} uses only a locally finite ordered cell system, conditional uniformity of selected parameters, recurrence of every level, and finite-change stability of the cells; iid cells and marker-defined boundaries are not required. These properties hold here: a finite label edit affects only finitely many fixed potential cells, and $b(L)\subset\Z$. Thus the same proof applies conditional on $W$. The reset recursion and parent differences preserve conditional probability; the integer-discrepancy estimate gives simultaneous absorption, and the finite descendant closure lifts every edited parent system. Hence $\Delta\beta=\alpha$ is finitary in both directions, sends $E(L)$ onto $E(L\cap\ker C)$, and has displacement congruent to $z$ modulo $\Z v$. Zero output charge forces this displacement to be $z-(C(z)/d)v$.

Undo relocation. All ordinary cells are unchanged by both maps, so only reserved slots can change. For a one-slot edit outside the reserve having zero charge, choose lifts with identical selected coordinates: the phase recursions agree and the edit remains precisely that edit. The finite-window formulas and common conull domains are those of Lemma~\ref{lem:charges}; the additional relocation uses only finite phase searches. Compose for finitely many equations.
\end{proof}

\section{Finitary conjugacy over the dyadic odometer}\label{sec:stabilized}
This section supplies the single limiting construction used in the proof. For countable bases we use the same definition of $\Psys(p)$. Countable finite-entropy laws are included because the residual alphabets need not remain finite.

\begin{theorem}[Stabilized finitary conjugacy]\label{th:stabilized}
Let $p,q$ be positive probability vectors on finite or countable alphabets, with
$0<H(p)=H(q)<\infty$. Then
\[
 \Psys(p)\times\Usys_4\times W
 \fin\Psys(q)\times\Usys_4\times W.
\]
The isomorphism fixes $W$ pointwise and has the coordinatewise finitary property over $W$ specified above. The relation on $W$ is equality.
\end{theorem}

\subsection{A finite reservoir of geometric variables}\label{sec:reservoir}
There is one auxiliary uniform four-letter row, viewed as two fair bits at every site. Conditional on $W$, partition its positions into layers $m\ge1$, with $v_2(w+i)=m-1$. By an aligned dyadic interval of length $2^m$ we mean $[b,b+2^m)\cap\Z$ with $w+b=0\pmod{2^m}$. Its unique layer-$m$ position is $b+2^{m-1}$. These intervals partition the physical sites, and the offset of zero in its interval is uniform on $\{0,\ldots,2^m-1\}$. Each layer is an iid uniform four-letter row in its ordinal indexing, independently of the other layers.

\begin{lemma}[Geometric reservoir]\label{lem:geom}
The uniform four-letter row over $W$, with its full finite-change relation in each fiber, is finitarily isomorphic to the independent geometric layers just described, with one variable $G$ of law $\Prob(G=j)=2^{-j}$, $j\ge1$, per position. On each layer the relation is
\[
 G\mathrel{\Rr_{\rm geom}}G'
 \quad\Longleftrightarrow\quad
 G_i=G_i'\ \text{off a finite set},\qquad
 \sum_i(G_i'-G_i)=0.
\]
The product relation permits changes in finitely many layers.
\end{lemma}
\begin{proof}
On each ordinal layer use Lemma~\ref{lem:charges} to impose conservation of the total number of ones among the two bits per site. We identify this restricted relation with the geometric relation.

Represent $G_i$ by $0^{G_i-1}1$. Put $G_i$ openings, in reverse word order, followed by two closings at site $i$. Their intensities agree. Ordered matching therefore assigns every digit to a closing, where it is emitted. The resulting two-bit row is iid and fair. Indeed, start the stack procedure at a finite left boundary: add a word at every site, and at each closing reveal the next digit of the most recent unfinished word. The choice of word depends only on previously revealed digits. The geometric memoryless law makes the next digit fair; use an independent fair fallback if the stack is empty. As the boundary tends to minus infinity, every finite collection of closings eventually uses its actual matched openings, so the iid law persists in the limit. Conversely, starting at a given word's arrival, ignore older unfinished words, which never have priority over it or its younger successors. Reading until that word finishes recovers it in a finite window. Forward matching is also a finite search.

For the inverse relation, match one opening at each word start to terminal bits (ones). A finite digit edit conserving their number changes finitely many start--end pairs. Outside a finite interval containing the raw edit and changed endpoints, the most recent unfinished start is unchanged. Only finitely many words receive changed digits or assignments; include all such words. Outside this collection assignments agree, so the collection receives the same set of digit positions before and after the edit. Its total length is conserved. Conversely, a finite word edit conserving total length changes finitely many digit-slot pairs; the number of terminal bits is unchanged since each word supplies one. This proves both relation inclusions.

Each layer map commutes with its ordinal shift. A physical query locates its layer from finitely many phase digits and then uses that layer's finite search. Finite edits involve finitely many layers in both directions, proving the assertion for the whole reservoir.
\end{proof}

We will consume geometric layers of strictly increasing indices $m$; one such layer supplies one independent geometric variable per block of length $2^m$. Its entropy per block is $2\log2$. For any number $a\in[0,1]$ there is a subset $B\subseteq\N$ with $\Prob(G\in B)=a$, by binary expansion. The entire variable $G$ is discrete and a finitary query; testing membership in $B$ uses its finite value. This is a statement about finitary maps, not effective computability of arbitrary real parameters.

\subsection{Two finite-block constructions}\label{sec:packets}
We give the combinatorial estimates for countable laws, since residual alphabets will generally be countable. At a stage let $h>0$ be the entropy density of the current canonical typed array. In an aligned block of length $l=2^m$, the number $n_t$ of type-$t$ slots satisfies $|n_t-l\lambda_t|\le1$. List the slots within each type in physical order. The full word law is $\bigotimes_t r_t^{\otimes n_t}$. There are only finitely many possible count patterns for a fixed $l$. On two sides use their joint count pattern $\alpha$ as a common block type. Both sides can determine $\alpha$ from the phase alone. Zero-intensity patterns are ignored.

\begin{lemma}[Exact common-rank templates]\label{lem:templates}
Suppose two canonical typed arrays have the same positive entropy density $h$. Given $\epsilon>0$, for all sufficiently large dyadic $l$ one can choose a common integer $K\ge2$ and, for each side and each block type $\alpha$, partition a set of word probability at least $1-\epsilon$ into equal-weight packets of cardinality $K$, each within a full typed histogram class. Each rank $r\in\{1,\ldots,K\}$ has a partial-word template, depending on the side and block type but not on the packet label, specifying all but at most $\epsilon l$ slots, and every good word of rank $r$ agrees with this template. One may choose $\log K/l$ arbitrarily close to $h$ from below. For every side and block type the exceptional word set has positive probability if $l$ is sufficiently large.
\end{lemma}
\begin{proof}
We spell out the estimate to avoid using any unproved finite-alphabet uniformity for a countable law. Choose a small $\gamma>0$, then $0<\delta<\gamma h/4$. For each type choose a finite set of retained letters $F_t$; collapse the others to a single letter $*$. Denote the truncated law by $\bar r_t$. Choose these sets so that the entropy density of the truncated laws is as close to $h$ as desired and the total omitted mass per unit length is small. In a template of type $t$ prescribe exactly $k_{t,b}=\lfloor(1-\gamma)n_t r_t(b)\rfloor$ occurrences of each $b\in F_t$ and leave the other positions unspecified. With sufficiently small $\gamma$ and tail masses, the total number of unspecified slots, over the finite type set, is less than $\epsilon l$ for large $l$.

Consider words with truncated empirical distributions close to their respective laws, within a fixed tolerance smaller than the available $\gamma$-slack at every retained letter. Their probability tends to one uniformly over the finitely many possible count patterns as $l\to\infty$, by the law of large numbers for each finite truncation. A full typed histogram class $\nu$ with such truncated histogram has size $N_\nu$ at least the size of its truncated class. Stirling's formula for the finite truncations yields $\log N_\nu\ge l(h-\delta/2)$, for large $l$, provided the truncations and tolerances were chosen for a given small $\delta>0$.

For a uniformly sampled template, let $P_\nu$ be the probability of compatibility with a fixed word in class $\nu$. It depends only on the truncated histogram. If $C_\nu$ denotes the number of completions of any template in that full class, double counting gives $P_\nu=C_\nu/N_\nu$. Equivalently the compatibility probability can be calculated in the truncated class by a ratio of multinomial coefficients, with the specified counts subtracted. For a nonnegative finite vector $v$, write $|v|=\sum_i v_i$ and put $\Phi(v)=|v|\log|v|-\sum_i v_i\log v_i$, with $0\log0=0$. Concavity of entropy gives $\Phi(v+w)\ge\Phi(v)+\Phi(w)$, and $\Phi(cv)=c\Phi(v)$. At the limiting truncated histogram the remaining mass vector is $\gamma\bar r_t+(1-\gamma)\bar r_t(*)\delta_*$. Therefore its multinomial entropy per slot is at least $\gamma H(\bar r_t)$. Stirling's formula and continuity on the finite truncated simplex therefore give
\[
 -\log P_\nu\le l(1-\gamma)h+o(l)+l\xi,
\]
with $\xi$ as small as desired by reducing the tolerance. Choose the tolerance so that $\xi<\gamma h/4$. The same choices can be made on both sides with their common $h$. For $K=\lfloor e^{l(h-\delta)}\rfloor$, the mean number $KP_\nu$ of compatible templates grows exponentially uniformly over all typical truncated histograms. Also $K/N_\nu$ tends to zero exponentially.

Independently sample $K$ templates with the prescribed counts, allowing repetitions (the rank indices distinguish repeated templates). Compatibility and its probability depend only on the truncated word. Since the number of truncated words is at most exponential in $l$, while $KP_\nu$ grows exponentially, the Chernoff bound and a union bound over this finite set yield a deterministic sample for which every typical word has at most $(1+\zeta)KP_\nu$ compatible ranks, for any fixed $\zeta>0$. The same bound holds for all full words with that truncation, so no union bound over the countable full alphabet is needed. For a set of template ranks $J$, counting compatible edges in the full histogram class gives at least
\[
 \frac{|J|C_\nu}{(1+\zeta)KP_\nu}=\frac{|J|N_\nu}{(1+\zeta)K}
\]
distinct neighboring words. This is the capacitated Hall condition: replace each rank by $M_\nu=\lfloor N_\nu/((1+\zeta)K)\rfloor$ copies and apply Hall's theorem. It assigns $M_\nu$ distinct words to every rank, with all assignments disjoint. Form $M_\nu$ packets by taking one word of each rank in each. Each full class is finite, even for a countable alphabet, and there are only countably many full histograms. The covered proportion is at least $(1+\zeta)^{-1}-K/N_\nu$. Taking small $\zeta$ and large $l$ proves the probability assertion. The templates are fixed for each block type, independently of the packet label. A constant word within each type gives a full class of size one and positive probability, hence is exceptional when $K\ge2$. The choices of $\gamma,\delta$ allow $\log K/l$ to approach $h$ from below.
\end{proof}

\begin{lemma}[Binary packets in displacement classes]\label{lem:binary}
Fix a subgroup $L$ as in Section \ref{sec:sparse}. Within each block type, define
\[
 u\equiv_L v\quad\Longleftrightarrow\quad \nu(v)-\nu(u)\in L,
\]
where $\nu$ is the old typed histogram. Partition every such class of size $N$ into packets with cardinalities the distinct powers of two in the binary expansion of $N$. Write $J$ for the number of fair rank bits of a word in its packet. Uniformly over the allowed count patterns, $\E J/l\to h/\log2$ as $l\to\infty$. Moreover, for any two distinct words of the same $L$-class, a uniformly random such partition puts them in one packet with probability at least $1/3$, and this constant is sharp.
\end{lemma}
\begin{proof}
For a finite-entropy countable law the entropy of the histogram of $n$ iid letters is $o(n)$. Indeed, truncate to a finite alphabet as in Lemma \ref{lem:templates}. If $F$ is the retained alphabet, its truncated histogram has entropy at most $|F|\log(n+1)$. Given the truncated histogram, the number of omitted labels is known. Their values in their original order, conditional on the truncated word, are iid with the normalized tail law; their distribution depends on that word only through their number. Thus their average conditional entropy is $n(H(r)-H(\bar r))$, and they determine the full histogram together with the truncated one. Consequently
\[
 H(\nu(X_1\cdots X_n))\le |F|\log(n+1)
                  +n\bigl(H(r)-H(\bar r)\bigr).
\]
Divide by $n$, let $n\to\infty$, and then increase the finite truncation. This proves the assertion, and summing over finitely many types gives $o(l)$ for the full typed histogram. Each $L$-class has constant word probability because $L$ is contained in the equal-product group. Its size is finite: infinitely many words of the same positive probability cannot have total probability at most one. The $L$-class of a word $X$, denoted by $\mathcal C_L(X)$, is a function of its full typed histogram, so $H(\mathcal C_L(X))\le H(\nu(X))=o(l)$. Conditional on its class the word is uniform. Consequently
\[
 \E\log N=H(X)-H(\mathcal C_L(X))=\sum_t n_tH(r_t)-o(l)=lh-o(l).
\]
The argument uses no saturation of $L$.

For a binary packet decomposition, $\log_2 N-\E(J\mid N)$ is bounded by $3$: if $2^k\le N<2^{k+1}$, a packet with $2^{k-d}$ elements has probability at most $2^{-d}$, and $\log_2 N-(k-d)<1+d$. As the packet probabilities sum to one, the expectation is less than $1+\sum_{d\ge1}d2^{-d}=3$. Thus $\E J/l\to h/\log2$. Let $s_1,\ldots,s_j$ be the distinct binary packet sizes and put $Q(N)=\sum_i s_i(s_i-1)$. Randomly permuting the class before dividing it into packets gives two distinct words the same-packet probability $Q(N)/(N(N-1))$. Write $N=s+r$, where $s$ is its largest binary power and $0\le r<s$. Since $Q(N)=s(s-1)+Q(r)$,
\[
 3Q(N)-N(N-1)
 =2s(s-r-1)+3Q(r)-r(r-1)\ge0
\]
by induction from $Q(0)=Q(1)=0$. This gives the bound $1/3$ for $N\ge2$. Equality holds for $N=2^j-1$, $j\ge2$, proving sharpness.
\end{proof}

\subsection{Extraction and exact relations}\label{sec:extract}
The residual arrays have the same entropy density $h>0$ and subgroups $L_p,L_q$. Group their slots in aligned blocks of length $l=2^m$, with $m$ a fresh reservoir index, and adjoin that block's geometric variable $g$. The common block type $\alpha$ records both sides' count patterns. On either side the grouped law is $a_\alpha(x,g)=r_\alpha(x)2^{-g}$. Its displacement subgroup $M$ requires zero sums within each $\alpha$, expanded old displacement in $L$, and zero total change of $g$. These conditions imply equal products.

\begin{lemma}[Packet extraction]\label{lem:extract}
Partition the grouped symbols into finite equal-weight packets, each having a fixed $g$ and old words in one $L$-class. Write $C$ for the packet, $R$ for its uniform rank, $K(C)$ for its size, and $u_C$ for a representative old word. After an arbitrarily sparse correction the following are finitary product decompositions.
\begin{enumerate}
\item If $K(C)\in\{1,K\}$, put $A=1_{\{K(C)=K\}}$ and extract $V=R$ on success and $V=*$ otherwise. Impose preservation of success counts for each $\alpha$. The extracted relation preserves those flag counts. Relocate the residual labels to canonical types $(\alpha,A)$ with their conditional laws. Their subgroup $L'$ requires zero sums within these types, expanded representative displacement in $L$, and zero expanded geometric sum.
\item If $K(C)=2^{J(C)}$, extract the $J(C)$ fair bits. Impose preservation of total $J$ and match the bits to canonical slots of their intensity. The extracted relation is full finite change. The residual has types $\alpha$, the packet-label law, and subgroup $L'$ requiring zero type sums, expanded representative displacement in $L$, zero expanded geometric sum, and zero total change of $J$.
\end{enumerate}
The residual is independent of the extracted layer given $W$, and $L'$ is contained in its typed equal-product group. The correction reserve is phase-recognizable. In (2), a related pair differing within one packet at a single nonreserved grouped slot has identical residuals.
\end{lemma}
\begin{proof}
Apply Lemma~\ref{lem:sparse} to $M$ using only the additional success-count equations in (1), or the additional total-$J$ equation in (2). The expanded $L$ condition and geometric conservation remain part of $M$. In (1), conditional on $V,W$, the remaining packet labels are independent with laws conditioned on $(\alpha,A)$; use Lemma~\ref{lem:relocate}. In (2), conditional on $C,W$, the rank bits are independent and fair; match them to fixed slots and relocate the packet labels. These conditional laws prove independence. The source lists are local functions of $V$ in (1), and of $C$ through the finite integer $J(C)$ in (2); a finite edit therefore changes only finitely many lists. Their mean lengths are finite: in (2), the conditional rank entropy is at most the finite block entropy. The hypotheses of Lemma~\ref{lem:relocate} apply, giving finitarity and finite-edit stability in both directions.

For any old word $x$ in packet $C$, $\nu(x)-\nu(u_C)\in L$. Thus the old displacement $z$ of an edit and its representative expansion $z_C$ satisfy
\[
 z-z_C\in L,\qquad z\in L\ \Longleftrightarrow\ z_C\in L.
\]
The geometric value is constant in a packet. Hence old-displacement membership and geometric conservation depend only on $C$. The imposed success-count or bit-count equation gives finite-edit stability of the matchings. Forward and inverse relocation preserve the type-label counts. Consequently recombining any pair in the stated product relation changes only finitely many grouped labels, with the correct representative, geometric and conservation conditions; the displayed equivalence gives exactly $M$. This proves both relation inclusions, after undoing the correction.

The residual weights are $K^A a_\alpha(u_C,g)/\Prob(A\mid\alpha)$ in (1), and $2^{J(C)}a_\alpha(u_C,g)$ in (2). The extra factors cancel by the stated count equations; the remaining products cancel by the representative and geometric conditions. This proves the equal-product assertion. Finally, the edit in the last assertion has zero $J$-charge and avoids the reserve, so Lemma~\ref{lem:sparse} leaves it unchanged; deleting its rank makes the residuals equal.
\end{proof}

\subsubsection*{A decoding stage}
Choose the common $K$ of Lemma~\ref{lem:templates}. If $g_{s,\alpha}$ is side $s$'s good-word probability, put $c=\min_{s,\alpha}g_{s,\alpha}$ and choose geometric values of probability $c/g_{s,\alpha}$. A block succeeds when its word is good and its geometric value belongs to that set. Use the size-$K$ packets on success and singleton packets otherwise. Lemma~\ref{lem:extract}(1) then gives on both sides
\[
 \Prob(V=*)=1-c,\qquad \Prob(V=r)=c/K\quad(1\le r\le K),
\]
with the same flag-count relation.

On success the rank template certifies the specified old coordinates independently of $C$. Outside the phase-recognizable reserve these are also the pre-correction values. Here is a useful quantitative bound. Put $\Lambda=\sum_t\lambda_t$, let $d$ be the number of types and $N_l=l\Lambda+d$, and suppose templates omit at most $a l$ slots. If $f=1-c$ and the reserved grouped-slot intensity is at most $\eta$, the intensity of uncertified old slots is at most
\begin{equation}\label{eq:certificate-error}
 a+fN_l/l+\eta N_l.
\end{equation}
The three terms account for holes, failed blocks, and reserved blocks. Stationarity and a union bound make the probability of any uncertified slot in a fixed finite physical interval $I$ at most $|I|$ times \eqref{eq:certificate-error}; no independence is required. Choose $a,f$ small, then $l$ large and $\eta$ small. Every slot in $I$ is therefore certified with arbitrarily high probability. These finite cylinder certificates use only the ranks, flags and phase digits, and remain unchanged at all later stages.

The residual entropy density is $h+2\log2/l-H(V)/l$, the same on both sides. It stays positive, since $C$ records $G$, and the rank is independent of $G$ given $A$:
\[
 H(C\mid V,\alpha)\ge H(G\mid A,\alpha)
 \ge 2\log2-\log2=\log2.
\]

\subsubsection*{An absorption stage}\label{sub:absorb}
Fix an original relation generator, and let $b$ be the probability that its current residual pair differs. Choose $R$ so that all differences lie in $[-R,R]$ except with arbitrarily small probability. The offset of zero in its dyadic block is uniform; the probability of a block boundary within distance $R$ is at most $(2R+1)/l$. Thus that block contains all the differences with arbitrarily high probability, without requiring independence from the phase. Choose the fresh reservoir index sufficiently high that its two geometric layers agree except with arbitrarily small probability; the justification is given in the limiting proof below. On this good event, a nontrivial pair differs in one grouped slot, in two words of the same $L$-class with the same geometric value.

Partition the $L$-classes into binary packets by Lemma~\ref{lem:binary}. Their unthinned bit intensities $\lambda_p^*,\lambda_q^*$ tend to $h/\log2$. Put $\lambda=\min(\lambda_p^*,\lambda_q^*)>0$. On side $s$, retain all rank bits only for geometric values in a set of probability $\lambda/\lambda_s^*$; otherwise keep the entire word. This makes the bit intensity exactly $\lambda$ on each side, with thinning failure tending to zero. The residual label retains $G$ and the packet information. Apply Lemma~\ref{lem:extract}(2), with singletons on thinning failure. The common layer consists of fair bits with full finite-change relation. The residual entropy density is $h+2\log2/l-\lambda\log2\ge2\log2/l>0$; the inequality follows since conditional rank entropy is at most old-word entropy.

Randomly choose the packet tables on the selected generator's side. Conditional on its good nontrivial pair, same-packet probability is at least $1/3$. Averaging gives deterministic tables with that success bound; bit intensities depend on packet sizes, not their membership. Subtract the small probabilities of thinning failure and a reserved grouped slot. This is valid even when the edit event depends on the geometric value, since its marginal thinning-failure probability is small. The probability that the block containing zero is reserved is $l$ times the reserved block intensity, which may be chosen arbitrarily small after $l$.

On the remaining success event, a single nonreserved within-packet edit has identical residuals by Lemma~\ref{lem:extract}. More explicitly, let $U$ be disagreement of the entire fresh auxiliary layer, $B$ the union of $U$ and the localization failures, and $q$ the marginal thinning-failure probability. With reserve intensity $\eta$, the deterministic packet tables may be chosen so that
\[
 b_{\rm new}\le\tfrac23 b+\tfrac13\Prob(B)+\Prob(U)+q+l\eta.
\]
Indeed, packet co-membership removes at least one third of the old disagreements outside $B$, apart from thinning and reserve failures; a previously equal residual can become unequal only on $U$. Taking the four error terms small gives
\begin{equation}\label{eq:contract}
 b_{\rm new}\le\tfrac23 b+\epsilon.
\end{equation}
At either kind of stage, equal residuals stay equal whenever the fresh auxiliary layer agrees, because the stage depends only on those inputs.

\subsection{The infinite construction}\label{sec:limit}
We first isolate the limiting argument. All products in the following lemma are conditional products over the common phase $W$. Each system has countably many discrete coordinates, with the finite-phase-residue convention for finitary maps. Relations fix the phase.

\begin{lemma}[A criterion for a finitary limit]\label{lem:certified-limit}
For $s\in\{p,q\}$, suppose the initial system consists of a residual system $\mathcal X_{s,0}$, auxiliary layers $\mathcal A_1,\mathcal A_2,\ldots$, and a retained auxiliary system $\mathcal B$, conditionally independent over $W$. Their specified relations are countable and probability preserving; the product relation permits changes in only finitely many of the layers $\mathcal A_n$. Suppose there are relative finitary isomorphisms
\[
 T_{s,n}:\mathcal X_{s,n-1}\times\mathcal A_n
       \longrightarrow\mathcal Y_n\times\mathcal X_{s,n}
       \qquad(n\ge1)
\]
identifying the specified product laws and relations. The law and relation of $\mathcal Y_n$ are the same on both sides, and each stage leaves earlier extracted layers and all other auxiliary layers unchanged. Assume the following conditions.
\begin{enumerate}
\item For every $s,k$, each coordinate of the stage-$k$ residual is almost surely determined by a finite certificate using only $W$ and the extracted layers $\mathcal Y_{k+1},\mathcal Y_{k+2},\ldots$. Here a certificate is a finite cylinder condition that implies the coordinate's value on a fixed conull domain.
\item For every member $g$ of a countable generating family of the initial relation on either side, the residual configurations of $x$ and $gx$ agree at every sufficiently late stage, almost surely.
\end{enumerate}
Then retaining all extracted layers and $\mathcal B$ gives a relative finitary isomorphism of each initial system onto the same conditional product system
\[
 \Omega=\Bigl(\prod_{n\ge1}\mathcal Y_n\Bigr)\times\mathcal B,
\]
whose relation permits related changes in finitely many extracted layers and the specified relation on $\mathcal B$.
\end{lemma}
\begin{proof}
The finite-stage identities give the stated conditional product law on $\Omega$. Every output coordinate is finitary, since it is produced at a finite stage. Condition (1) recovers $\mathcal X_{s,0}$. The inverse of stage $n$ recovers the consumed layer $\mathcal A_n$ from $\mathcal Y_n$ and the stage-$n$ residual; each of its finitely many residual queries has a finite certificate in layers strictly after $n$. Thus every consumed auxiliary coordinate is finitarily recovered from layers with indices at least $n$. The retained system is unchanged. These recoveries make the output map injective on a conull Borel set; the Borel inverse theorem and the common output law give a finitary inverse on a conull range.

For a generating original edit, the auxiliary layers agree eventually, and condition (2) gives eventual residual equality. Consequently all sufficiently late extracted layers agree. The exact finite-stage relation identities give the forward inclusion. Conversely, take a related pair of outputs and choose $k$ beyond their last differing extracted layer. Condition (1) makes their stage-$k$ residuals equal, and does the same at every later stage. Inverting stage $n>k$ therefore shows that their $\mathcal A_n$ coordinates agree. At stage $k$ their complete states are related: the residuals and all later auxiliary layers agree, the first $k$ extracted layers satisfy their specified relations, and the retained systems are related. Inverting the first $k$ stages gives the original relation.

First intersect the source conull sets for all coordinates, stages and generators, and remove the saturations of their complements under the source relations and translations. The injective Borel output maps have conull Borel images $E_p,E_q$. In the common target, remove the saturation of $\Omega\setminus(E_p\cap E_q)$ under its countable probability-preserving relation and translations. The remainder $E$ is conull and invariant. Restrict each source to the inverse image of $E$; the forward relation inclusion makes these restrictions invariant. Both maps now have the same range, and all assertions hold simultaneously. Equivariance follows from the finite stages.
\end{proof}

\begin{proof}[Proof of Theorem~\ref{th:stabilized}]
Convert each uniform factor by Lemma~\ref{lem:geom}. Initially the residual is the original row, with its zero-count-sum, equal-product displacement group. The extraction identities maintain independent residuals of the same positive finite entropy density, independent of earlier common layers and unused geometric layers conditional on $W$.

\emph{Scheduling and absorption.} Enumerate the equal-weight finite-substitution involutions generating the original relations on both sides, including the uniform factors. For each generator $g$, reservoir conversion changes only a random finite set $A_g$ of geometric layers. Therefore
\[
 \Prob(A_g\cap[M,\infty)\ne\varnothing)\longrightarrow0.
\]
Fix summable errors $\epsilon_n>0$. Alternate decoding and absorption, using a deterministic schedule that selects every generator infinitely often and selects only among the first $n$ generators at stage $n$. Choose the finite request list and inverse-query window at a decoding stage, or the selected generator and localization window at an absorption stage, before choosing the fresh index $m_n$. Take $m_n$ larger than all previous indices. Its entire-layer disagreement probability is made sufficiently small for each of those generators, and $2^{m_n}$ sufficiently large for all block estimates, that the total error in \eqref{eq:contract} and in the nonselected-generator bound is at most $\epsilon_n$. Finite windows and packet tables are deterministic choices; the averaging in the absorption step requires no additional random input.

If $b_n(g)$ is the residual-disagreement probability, then eventually
\[
 b_n(g)\le b_{n-1}(g)+\epsilon_n,
 \qquad b_n(g)\le\tfrac23 b_{n-1}(g)+\epsilon_n
 \quad\hbox{when $g$ is selected}.
\]
Thus $b_n(g)\to0$: adding the error tail makes the sequence nonincreasing, and a positive limit contradicts repeated contraction. Almost surely $A_g$ is finite, so after its last consumed layer, equal residuals remain equal forever. The disagreement indicators are then nonincreasing; Fatou's lemma and $b_n(g)\to0$ give eventual equality. This is condition (2) of Lemma~\ref{lem:certified-limit}.

\emph{Certificates from every extracted tail.} Index residual labels by type and ordinal slot, located by finite phase searches. At decoding stages dovetail finite request lists so that each coordinate of each earlier residual is requested infinitely often. A requested stage-$k$ coordinate, $k<n$, is obtained by finitely inverting stages $k+1,\ldots,n-1$. Its inverse has a finite cylinder certificate involving the intervening extracted layers, the stage-$(n-1)$ residual, and phase digits. These are literal cylinder conditions implying the value on the fixed conull domain. There are only countably many such finite patterns, so one may choose the first valid certificate satisfied at the current point in a fixed enumeration; no effective algorithm for deciding validity is asserted. A deterministic finite physical window $I_n$ contains all residual queries for the request list, on both sides, except with probability $\epsilon_n/2$.

Choose the next decoding stage so that every old residual slot in $I_n$ has a rank-template certificate, except with probability $\epsilon_n/2$. Substitute these certificates in the inverse cylinder conditions. The resulting finite cylinder records the new ranks and flags and enough phase digits to verify the block types and that the queried blocks avoid the correction reserve. It determines the requested coordinate using only extracted layers strictly after $k$. Those layers never change, so the certificate is permanent. Summability and Borel--Cantelli, followed by intersection over all requests, give condition (1) for every intermediate residual, not merely the initial one. Inverting stage $n$ then recovers its consumed geometric layer from the extracted layers of index at least $n$.

Apply Lemma~\ref{lem:certified-limit}, retaining all never-consumed geometric layers as $\mathcal B$, with the relation permitting edits in only finitely many of those layers and the prescribed equal-sum finite edit in each. This is the finite-support product relation inherited from Lemma~\ref{lem:geom}. Every common layer has its explicitly specified countable probability-preserving relation: the flag-count relation or the fair-bit finite-change relation. The resulting maps $\Psi_p,\Psi_q$ have the same conditional product target and identify the relations in both directions. Compose $\Psi_q^{-1}\Psi_p$ and undo the reservoir conversion, whose inverse is finitary, to obtain the theorem.
\end{proof}

\section{Replacing the dyadic phase by a binary shift}\label{sec:odometer}
The reset construction also supplies a clock when its phase is retained.

\begin{lemma}[The binary clock]\label{lem:clock}
Let \(Y=\{0,1\}^{\Z}\) have fair product measure. The system \(\U_2\)
is finitarily isomorphic to \(Y\times W\), with product probability, transformation
\[
                  T(y,w)=(Sy,w+y_0),
\]
and relation \(\mathcal C\) defined by
\begin{equation}\label{eq:clockedit}
 \begin{split}
 (y,w)\mathrel{\mathcal C}(y',w')\quad\Longleftrightarrow\quad&
 y_i=y'_i\text{ off a finite set},\\
 &\sum_{i\in\Z}(y'_i-y_i)=0,\qquad
 w'-w=\sum_{i<0}(y'_i-y_i)\quad\text{in }\Z_2.
 \end{split}
\end{equation}
Here finitary queries of $w$ ask for finitely many dyadic digits.
\end{lemma}
\begin{proof}
Use $U=010$, $V=000$, $M=11110$, and cells from one marker $M$ to the next. A selected level-$n$ cell is $MU^{K-1-t}V^t$, $K=2^n$, $0\le t<K$. Its length is $3K+2$ and its number of ones is $c_n-t$, with $c_n=K+3$. As in Lemma~\ref{lem:charges}, the $t$'s are conditionally independent uniforms and every level recurs on both tails.

Copy ordinary cells, adding their numbers of ones to the phase, and use \eqref{eq:reset} on selected cells. A level at least $j$ resets the outgoing residue to $c_n-t\pmod{2^j}$, so every phase residue is determined by a finite past search. Write $y$ for the output and extend the phase to all physical boundaries by $s_{i+1}=s_i+y_i$. Put $w=s_0$. Translation gives $T(y,w)$ as stated. Conversely, from $(y,w)$ set
\[
 s_i=w+\sum_{0\le h<i}y_h\ (i\ge0),\qquad
 s_i=w-\sum_{i\le h<0}y_h\ (i<0),
\]
and recover $t=u-s_i\pmod K$ in a selected cell starting at $i$. Ordinary cells are copied. Uniqueness of the reset phases verifies the inverse. Both maps use finite windows and finite phase residues.

Successive conditioning makes $y$ fair iid. Adding $g\in\Z_2$ to all input selected coordinates preserves probability, fixes $y$, and sends $w$ to $w-g$. It is enough to use integer $g$: conditional laws may be chosen invariant under this countable dense subgroup, and continuity of translations then makes them Haar on $\Z_2$. This proves the product law.

For a finite input edit the phases agree far to the left. On the common right tail their integer discrepancy obeys \eqref{eq:mart} and eventually vanishes. The outputs differ finitely and have zero total difference of ones; summing the phase increments to zero gives exactly \eqref{eq:clockedit}. Conversely, that equation makes the inverse phases agree on both far tails, hence the inverse inputs agree there. The simultaneous absorption event and null-saturation convention of Lemma~\ref{lem:charges} complete the relation check.
\end{proof}

\begin{proposition}\label{prop:unclock}
Let $p,q$ be finite or countable positive probability vectors with
\newline$0<H(p)=H(q)<\infty$. Then
\[
 \Psys(p)\times\Usys_4\fin\Psys(q)\times\Usys_4.
\]
\end{proposition}
\begin{proof}
Split the four-letter row into two independent fair rows, and apply Lemma~\ref{lem:clock} to the first. Write $(y,w)$ for its output and $d=\sum_{i<0}(y_i'-y_i)$ for the phase change of a clock-related pair.

At every physical site regard the $p$-label and the second fair bit
as one joint label. At an active site $y_i=1$ keep its local label
in a first slot and create a second slot. Match the joint labels at
zero sites to these second slots by ordered matching. Supply and demand
have equal intensity $1/2$, so every partner is found by a finite search.
Conditional on $(y,w)$ this is a permutation of independent joint labels;
the paired labels, indexed along the active sites, form an iid row $z$
with base $p^{\otimes2}\otimes u_4$. Define
\[
 r_y(0)=0,\qquad r_y(i+1)-r_y(i)=y_i,
\]
so the pair at an active site $i$ has index $r_y(i)$ and pair zero is
at the first active site at or after zero. Unit translation becomes
\[
 (y,z,w)\longmapsto(Sy,S^{y_0}z,w+y_0).
\]

For a clock-related pair, the defining equations of $\mathcal C$ give
$r_{y'}(i)=r_y(i)-d$ on both far tails. The change in the matching lists
has zero total increment, so only finitely many pairs change. Consequently
the transported relation is exactly
\[
 (y,w)\mathrel{\mathcal C}(y',w'),\qquad
 z'\mathrel{\Rr_{p^{\otimes2}\otimes u_4}}S^d z.
\]
Indeed, the reindexing by $d$ aligns the unchanged tails, and the product
of the paired-label weights is the product of their individual weights.
This proves the weight condition in both directions, using the inverse
relocation for the converse. On an aligned finite interval the uniform
weights contribute the same constant factor $4^{-N}$ to both products.
Hence the fiber relation is precisely the product of
$\Rr_{p^{\otimes2}}$ and the full finite-change relation on the four-letter
row. This argument applies to countable bases without alteration.

Apply Theorem \ref{th:stabilized} to $p^{\otimes2},q^{\otimes2}$,
whose entropies are $2H(p)=2H(q)<\infty$, with the four-letter factor.
Write its fiber maps as $\psi_w$. Choose conull domains on which their
relation identities and
\[
 \psi_{w+d}S^d=S^d\psi_w\qquad(d\in\Z)
\]
hold simultaneously. The map $(y,z,w)\mapsto(y,\psi_wz,w)$ then
preserves the displayed transformation and relation in both directions,
and preserves probability by the conditional product laws. Undo the
relocation and clock on the target. Each requested coordinate uses a
finite active-row window and a finite phase residue, recovered by the
finitary matching and clock. The same holds for the inverse.
\end{proof}

\section{Recovering the unit shift}\label{sec:descent}
We remove the auxiliary row by using actual uniform factors in large product powers and then two consecutive tile lengths.

\begin{lemma}[Synchronized parsing]\label{lem:parse}
Let $U$ be a nonconstant unbordered word of length $m$ in a finite positive iid row, and let $l\ge m$. At a boundary read $l+1$ letters if the next $m$ letters form $U$, and $l$ letters otherwise. Almost every bilateral row has a unique tiling obeying this rule. Parsing and concatenation are finitary, equivariant, and identify the equal-product relations. The tile law at boundaries is iid with weights equal to the products of the raw letter weights.
\end{lemma}
\begin{proof}
Put $T=l+1$, and let $d$ be the last letter of $U$. Its first letter differs from $d$ since $U$ is unbordered. The word
\[
 (Ud^{T-m})^l
\]
synchronizes all incoming parses. Its only occurrences of $U$ start at multiples of $T$: a start in padding begins with $d$, and an overlapping start inside $U$ would give a border. An incoming boundary of offset $e\in\{1,\ldots,l\}$ first takes $e$ steps of length $l$, through residues $e,e-1,\ldots,1$ modulo $T$, reaching $eT$; thereafter it takes steps of length $T$. Offset zero does the same immediately. Thus all parses reach the common endpoint $lT$. Every decision before that endpoint reads only the displayed word.

The synchronizing word recurs on both tails by disjoint iid trials. Starting at an occurrence in the past gives a consistent unique parse. A finite search finds the tile at any specified site. Common synchronizers on either side of a finite raw edit ensure that the parses differ only on a finite interval.

The event that zero is a boundary depends only on the strict past: start at a past synchronizer; at a negative boundary $i$, either $i+l>0$ and both choices pass zero, or the next test reads at most $m\le l$ negative coordinates. Conditional on a boundary, the future is therefore iid, so every finite admissible list has probability equal to the product of its raw weights. The first-return map on the boundary event preserves its conditional probability; shifting finite lists by this map gives the bilateral iid tile law. The boundary event and its suspension levels partition the space, yielding exactly \eqref{eq:palm}, with mean roof $l+p(U)$. Finally, between common exterior boundaries, the product of tile weights equals the product of raw letter weights. This proves both relation inclusions.
\end{proof}

\begin{lemma}[Conjugacies on type rows]\label{lem:rooftypes}
Consider two stationary iid tilings with the same finite type set, positive type probabilities $c_j$, and type lengths $r_j$. Suppose the finite conditional label laws $a_j,b_j$ satisfy $\Psys(a_j)\fin\Psys(b_j)$ for every $j$. Then the tilings are finitarily isomorphic for unit translation and their full equal-product finite-edit relations.
\end{lemma}
\begin{proof}
On each side use Lemma~\ref{lem:charges} to impose preservation of each type count and of the product of conditional label weights within that type. The latter conditions are finitely many integer equations by the finitely generated weight-group argument in Corollary~\ref{cor:product}. They imply the original length and product conditions, since a type-$j$ tile has weight $c_ja_j(\alpha)$ and length $r_j$.

Keep the unlabelled type tiling. Conditional on it, the ordered type rows are independent iid rows of laws $a_j$; the origin's size bias depends only on type. Apply their given conjugacies. These maps commute with the row shifts, so changing the reference occurrence shifts both sides equally and gives an equivariant map of physical tilings. An ordinal finite window is found by a finite physical search, proving finitarity in both directions.

For a restricted edit, choose a common physical boundary to its left and use the first subsequent type-$j$ occurrence as ordinal zero in both type-$j$ rows. Equal total type counts make these ordinal identifications agree on both far tails. The rows therefore differ finitely, and their conditional-product condition is exactly $\Rr_{a_j}$. Their images are $\Rr_{b_j}$-related. Shift equivariance of the row conjugacy makes the physical output independent of this temporary choice of origin. There are finitely many types, so their finitely many changed occurrences form a finite physical edit satisfying all restricted conditions. The inverse is identical. Undo the target's integer correction to restore its full relation.
\end{proof}

\begin{lemma}[Finitary uniform splitting in powers]\label{lem:split}
For any nontrivial finite base $p$ and integer $D\ge2$, there is a positive integer $n$ and a probability-preserving system $Z$ with an invariant countable probability-preserving relation such that
\[
 \Psys(p)^n\fin\Usys_D\times Z.
\]
More explicitly, for any two distinct letters $a,b$, one may take
\[
 \sigma=Dp_a^{D-1}p_b,\qquad
 r=\lfloor\sigma^{-1}\rfloor+1,\qquad n=1+rD.
\]
The coding of $Z$ may use countable tile labels and their offsets at physical sites.
\end{lemma}
\begin{proof}
Choose two distinct positive-probability letters $a,b$. Among $D$ independent $p$-letters the $D$ arrangements of $a^{D-1}b$ form an equal-weight class. Record its class label and a uniform $D$-valued digit on that class; treat all other tuples as singleton classes. The probability of supplying a digit is $\sigma=Dp_a^{D-1}p_b>0$. Take $r=\lfloor\sigma^{-1}\rfloor+1$ independent copies at each site, so that $r\sigma>1$. Add an independent $p$-coordinate as a marker row, choosing a letter $e$ of probability $0<s\le1/2$. Corollary~\ref{cor:product} identifies this joint iid law, with its full equal-product relation, finitarily with the product of $1+rD$ copies of $\Psys(p)$.

The age $A_i$ of a site from the last occurrence of $e$, counting the marker itself as age zero, has law $s(1-s)^j$, $j\ge0$. Every value in $[0,1]$ is a subsum of these probabilities: each term is no larger than the subsequent tail, and the greedy choice of terms leaves a remainder at most the tail at every step. Choose a subset of ages of probability $1/(r\sigma)$. Retain the supplied digits at precisely those ages. The marker row is independent of the supply process, so the retained supply has intensity one exactly. All unretained digits will remain part of the residual.

Parse into renewal tiles beginning at each occurrence of $e$ and ending immediately before the next occurrence. This parsing is finitary and stable outside a finite interval under finite raw edits. If $w_U$ is the raw product weight of a renewal word $U$, its probability conditional on a starting marker is $(w_U/s)s=w_U$: the final factor requires the next marker. Thus the boundary tile law is iid, $\sum_Uw_U=1$, and the roof-length law is $s(1-s)^{L-1}$, $L\ge1$, with mean $1/s$. Thus concatenation and parsing identify the raw equal-product relation with the full equal-length, equal-product tile relation. The tile alphabet is countable. Let $K(U)$ be the number of retained supply digits in tile $U$, determined by its marker and class information. Impose the one equation of equal total $K$ in a finite tile substitution using Lemma~\ref{lem:charges}. The full stationary suspension law is unchanged; the correction need not preserve its boundary event pointwise. Delete the retained digits from each output tile to obtain its residual label $C$. Its roof $r_C$, its number $K(C)$ of deleted digits, and all supply positions are determined by $C$. There are exactly $D^{K(C)}$ raw lifts, all of weight $w_U$, so the boundary law of the residual tile is
\[
 v_C=D^{K(C)}w_U,\qquad w_U=v_CD^{-K(C)}.
\]
Deletion preserves the roof on each fiber. Hence the residual stationary law is the suspension of $v^\Z$ with roofs $r_C$ and mean roof $1/s$. Its size bias depends only on $C$, so conditional on the residual tiling all deleted digits remain independent uniforms.

Match all retained supplies to one demand at every physical site. Both intensities equal one, and the lists form a stationary ergodic process. Every partner is found by a finite search. The matched digit row is an independent uniform $D$-row conditional on the residual tiling; its law does not depend on that tiling. Conversely, the residual tiling determines the supply positions, so the inverse returns the digits to their slots. All maps are finitary. The residual relation is finite tile substitutions of the same physical length and same residual product weight, with the total $K$ conserved. The count condition imposed on the raw tile relation gives precisely this relation times the full finite-change relation on the digit row. To verify the assertion in both directions, balanced finite tile edits change only finitely many supply-demand pairs; the raw product identity above and equality of total $K$ give equivalence of the two weight conditions. Arbitrary finite digit changes introduce no weight difference. The residual relation is countable and probability preserving, by its equal-product cylinder description on stationary tiles. This defines $Z$ and proves the desired splitting. No decision whether an unmatched supply will remain unmatched forever is used, since the matching is exactly balanced.
\end{proof}

\subsection{Descent from large powers}

\begin{proof}[Completion of the proof of Theorem \ref{th:main}]
Write $P=\Psys(p)$, $Q=\Psys(q)$ and suppose their common entropy is positive. By Lemma \ref{lem:split}, choose powers $P^a,Q^b$ containing $\Usys_4$ as finitarily split-off factors. For $j\ge a+b$, retain the uniform factor within $P^a$ and repeatedly use Proposition \ref{prop:unclock} to replace each of the other $j-a$ copies of $P$ by $Q$. Then retain the uniform factor within $Q^{j-a}$ and replace the remaining $a$ copies of $P$. Thus the two steps are
\[
 P^a\times P^{j-a}\fin P^a\times Q^{j-a}
 \fin Q^a\times Q^{j-a},
\]
using the uniform factor in $P^a$ for the first arrow and the one in $Q^{j-a}$ for the second. Hence $P^j\fin Q^j$ for every $j\ge a+b$. Also a uniform factor split from $P^a$ remains split from every $P^k$, $k\ge a$, by adjoining the unused factors.

Suppose first that $p,q$ have nonconstant unbordered words of the same length $m$ and probability $\kappa$. Denote the laws of the other length-$m$ words, conditioned on not being the distinguished word, by $c_p,c_q$. The entropy decomposition is
\[
 mH(p)=h_2(\kappa)+(1-\kappa)H(c_p),\qquad
 mH(q)=h_2(\kappa)+(1-\kappa)H(c_q),
\]
where $h_2(\kappa)=-\kappa\log\kappa-(1-\kappa)\log(1-\kappa)$. Thus $H(c_p)=H(c_q)$. Choose $k$ so large that $P^k\fin Q^k$, $P^{k+1}\fin Q^{k+1}$ and $P^k\fin\Usys_4\times Z$. By Proposition \ref{prop:unclock},
\[
 \Psys(c_p)\times P^k\fin\Psys(c_p)\times\Usys_4\times Z
 \fin\Psys(c_q)\times\Usys_4\times Z\fin\Psys(c_q)\times Q^k.
\]
Parse both rows by Lemma~\ref{lem:parse}, with short length $m+k$ and long length $m+k+1$. The short type has probability $1-\kappa$ and conditional laws $c_p\otimes p^{\otimes k}$ and $c_q\otimes q^{\otimes k}$. The long type has probability $\kappa$ and conditional laws $p^{\otimes(k+1)}$ and $q^{\otimes(k+1)}$. The joint-to-product identification of Corollary~\ref{cor:product} is finitary. Thus the conditional type systems are finitarily isomorphic. Applying Lemma~\ref{lem:rooftypes} and undoing the finitary synchronized parsing gives $P\fin Q$.

To remove the common-word hypothesis, choose distinct letters $a,b$ of $p$ and $c,d$ of $q$. Let $h=H(p)=H(q)>0$ and take $t<1$ sufficiently close to one that $t>\max(p_a,q_c)$ and $H(t,1-t)<h$. For large $m$ set
\[
 u=p_b(p_a/t)^{m-1},\qquad v=q_d(q_c/t)^{m-1},\qquad s=1-t-u-v.
\]
For sufficiently large $m$, $s>0$ and $H(t,u,v,s)<h$. Split $s$ into a finite positive probability list of total mass $s$ so as to obtain an intermediate base $r$ of entropy $h$. Indeed, splitting $s$ with a law $a$ adds $sH(a)$, so take $H(a)=(h-H(t,u,v,s))/s$. Every finite positive entropy is attained by a finite positive law: choose $N$ with sufficiently large $\log N$ and vary $(x,(1-x)/(N-1),\ldots,(1-x)/(N-1))$ continuously between a point-mass limit and the uniform law. Name its first three letters $A,B,C$. The words $a^{m-1}b$ and $A^{m-1}B$ have the same probability, and so do $c^{m-1}d$ and $A^{m-1}C$. Each is unbordered and nonconstant for $m\ge2$. Apply the common-word case to each pair and compose. This proves assertion (2) of Theorem~\ref{th:main}. A relation isomorphism $F$ induces the isomorphism of $L(\Rr_p)$ and $L(\Rr_q)$ by transporting the convolution kernels along $(x,x')\mapsto(Fx,Fx')$. It sends $D_p$ onto $D_q$ and intertwines the shift automorphisms. This proves (2)$\Rightarrow$(3)$\Rightarrow$(4); Connes--St{\o}rmer entropy gives (4)$\Rightarrow$(1).

Finally let $J_p$ be the second isomorphism of Corollary~\ref{cor:product}. The conjugacy $J_qFJ_p^{-1}$ identifies $\sym(p)$ and $\sym(q)$ and is finitary in both directions, proving the equivalent finite-permutation formulation.
\end{proof}

\section{Reformulations in terms of algebras of operators}\label{sec:von-neumann} 

We explain in this section what Corollary~\ref{cor:product}, 
Theorem~\ref{th:stabilized}, and the subsequent reductions amount to in the framework of tracial von Neumann algebras $(M, \tau)$, by  
translating the measure-theoretic framework we have used for the proofs in Sections~\ref{sec:lattice}--\ref{sec:descent}  in terms  of  II$_1$ factors $M$ and  Cartan  subalgebras $D\subset M$, 
automorphisms of $M$ and of $D\subset M$. 

We first recall some generalities. Thus, a  tracial von Neumann algebra $(M, \tau)$ is  a unital $^*$-algebra $M$, always assumed to be generated linearly by its 
unitary elements $\mathcal U(M):=\{u\in M \mid uu^*=u^*u=1\}$, endowed with a trace $\tau$   
with the property that the unit ball of $M$ in the operator norm is complete in the Hilbert norm implemented by the trace.  Thus,  
$\tau:M \rightarrow \mathbb C$ is a linear functional that's positive ($\tau(x^*x)\geq 0, \forall x\in M$), 
faithful ($\tau(x^*x)=0$ implies $x=0$), unital $(\tau(1_M)=1$) and satisfies the traciality condition $\tau(xy)=\tau(yx), \forall x,y\in M$. 
This provides $M$ with two norms: 
the Hilbert norm $\|x\|_2:=\tau(x^*x)^{1/2}$, $x\in M$; the operator norm $\|x\|:=\sup \{\|xy\|_2\mid \|y\|_2\leq 1\}$. 
If one denotes by $L^2M$ the Hilbert space completion of $(M, \| \ \|_2)$, 
then the condition that the unit ball of $(M, \| \ \|)$ is $\| \ \|_2$-complete  is equivalent to the fact that the representation of $M$ on $L^2M$ by left multiplication operators is closed in the weak operator (wo) topology in $\mathcal B(L^2M)$. These topological conditions 
imply that  $\tau$ is completely additive and that if $x=x^*\in M$, then its functional calculus with Borel functions lies in $M$.

The most basic example is the function algebra $M=L^\infty([0,1])$, with $\tau$ given by the Lebesgue integral 
$\int \cdot \ \text{\rm d} \lambda$. Due to the dyadic 
identification $([0,1], \lambda)\simeq \Pi_{n=1}^\infty (\{0,1\}, \{1/2, 1/2\})_n$, it  can alternatively be viewed 
as the infinite tensor power 
$(D, \tau)=\overline{\otimes}_{n=1}^\infty (D_2, \tau_2)_n$  of the 2-dimensional function algebra with equal weights $(D_2, \tau_2)$. 

If  the center $\mathcal Z(M):=\{x\in M \mid xy=yx, \forall y\in M\}$ of the tracial algebra $(M, \tau)$ is equal to $\mathbb C 1_M$, 
then $M$ is called a factor. An example is the matrix algebra $\mathbb M_{k\times k}(\mathbb C)$ with $\tau$ its normalized trace $tr(x)=Tr(x)/k$. 
A II$_1$ factor is a tracial factor that's infinite dimensional. 
The most basic example is the so-called hyperfinite II$_1$ factor $R$ of Murray and von Neumann,  
defined as the infinite tensor product $(R, \tau)=\overline{\otimes}_k (M_{2 \times 2}(\mathbb C), tr)_k$ (\cite{MvN43}). 
It can be viewed as the non-commutative version 
of the function algebra of the unit interval, in its above dyadic representation $(D,\tau)$.  
Note that $(D, \tau)$ identifies naturally with the ``diagonal'' algebra 
$D\subset R$ given by the infinite tensor product of the diagonals $(D_2, \tau_2)_n$ of 
$(\mathbb M_2(\mathbb C), tr)_n$.  It is easy to see that $D$ is a Cartan subalgebra in $R$, 
i.e., it is maximal abelian in $R$ and its normalizer generates $R$. 

By \cite{MvN43},  $R$ is in fact the unique separable approximately finite-dimensional II$_1$ factor, 
so in particular for any $n\geq 2$ one has $(R, \tau)\simeq \overline{\otimes}_k (M_{n \times n}(\mathbb C), tr)_k$. 
By a celebrated result of Connes in \cite{ConnesAmen}, any amenable II$_1$ factor 
that's $\| \ \|_2$-separable  is isomorphic to $R$. 
Moreover, by \cite{CFW}, any two Cartan subalgebras of $R$ are conjugate by an automorphism of $R$. 

The tracial von Neumann algebras most relevant here are the convolution algebras
$M=L(\mathcal R)$ associated with countable measure-preserving equivalence relations $\mathcal R$
on a standard probability space $(X,\mu)$. Each such algebra consists of measurable kernels
defining bounded convolution operators, and the trace is given by  
$\tau(f)=\int_X f(t,t)\,d\mu(t)$ (see \cite{MvN36}, \cite{FM}, \cite{AP} for details). 
It has a natural Cartan subalgebra $L^\infty(X,\mu)\subset L(\mathcal R)$. The center of $L(\mathcal R)$ consists of the $\mathcal R$-invariant functions in $L^\infty(X,\mu)$.
Thus $L(\mathcal R)$ is a factor if and only if $\mathcal R$ is ergodic.
If $(X,\mu)$ is nonatomic, this factor is of type II$_1$.

It is important to notice that 
if $\mathcal R_i$ are equivalence relations on $(X_i, \mu_i)$, $i=1,2$, then an isomorphism of probability spaces $\Delta:(X_1,\mu_1) \simeq (X_2, \mu_2)$ that 
carries $\mathcal R_1$ onto $\mathcal R_2$ (modulo null sets), corresponds exactly to a trace preserving isomorphism of the Cartan inclusions 
$(L^\infty X_1\subset L(\mathcal R_1))\simeq (L^\infty X_2 \subset L(\mathcal R_2))$ (cf. \cite{Singer}, \cite{FM}).  It is this observation that's key to translating the measure preserving framework in Sections~\ref{sec:lattice}--\ref{sec:descent} in terms of operator algebras. 

Since finitarity is not an intrinsic property of an abstract Cartan inclusion, this section discusses only the 
versions of the statements in Sections~\ref{sec:lattice}--\ref{sec:descent} that do not require finitarity.

\subsection{Relations, Cartan subalgebras, and product states}
For a countable probability-preserving equivalence relation $\mathcal E$ on $(X,\mu)$, write 

\[M_{\mathcal E}=L(\mathcal E),\quad A_X=L^\infty(X,\mu)\subset M_{\mathcal E}.\]

For $f\in M_{\mathcal E}$, the trace is given by $\tau(f)=\int_X f(x,x)\,d\mu(x)$. 
If $F$ identifies $\mathcal E$ with a relation $\mathcal F$ on $Y$, then
\[ (\Phi_F f)(y,y')=f(F^{-1}y,F^{-1}y')\]
defines a trace-preserving isomorphism $M_{\mathcal E}\to M_{\mathcal F}$ carrying $A_X$ onto $A_Y$. If $FT=UF$, it intertwines the automorphisms induced by $T,U$. A subrelation gives an inclusion with the same Cartan subalgebra, while a product relation gives the tensor product of the two Cartan inclusions. The center is the algebra of $\mathcal E$-invariant functions; thus ergodicity is precisely the factor condition. 

These are the standard constructions of Feldman and Moore
\cite{FM}. 

There is a concrete matrix-algebra realization of the Connes-St{\o}rmer (abbreviated CS) model \cite{CS}, as described in (Section 2.2 of \cite{PopaRigidity}). Thus, for 
a positive probability vector \(p=(p_a)_{a\in A}\)
on a finite alphabet $A$, let $d=|A|$ and denote by $\varphi_p$ 
the state on $M_d(\mathbb C)$ with density $\operatorname{diag}(p_a)$. Then form the infinite tensor product in its product-state representation:
\[
 (\mathcal M_p,\phi_p)=\overline{\bigotimes}_{i\in\Z}(M_d(\mathbb C),\varphi_p).
\]
Then $R_p$ identifies with the centralizer $(\mathcal M_p)_{\phi_p}$, $D_p$ with the diagonal product algebra, and $\theta_p$ with the restriction of the tensor shift. Indeed, a matrix unit supported on a finite interval $I$ has modular eigenvalue
\[
 \frac{\prod_{i\in I}p_{a_i}}{\prod_{i\in I}p_{b_i}}.
\]
It lies in the centralizer exactly when the two products agree, which is the defining condition for $\Rr_p$. The product-state-preserving conditional expectations onto finite tensor intervals commute with the modular action and approximate the identity. Hence these local fixed matrix units generate the centralizer, giving the stated identification. For the uniform base $u_D=(1/D,\ldots,1/D)$, this is simply the tracial tensor shift on $\overline{\bigotimes}_{\Z}M_D(\mathbb C)$.

\subsection{Integer constraints as fixed-point algebras}
In the notation of Section~\ref{sec:lattice}, put $M_L=L(E(L))$, let $A$ be the diagonal algebra of the stationary tiling, and let $\vartheta_L$ be induced by unit translation. For $(x,y)\in E(L)$ let $z(x,y)$ be the count displacement from $y$ to $x$, computed between common exterior boundaries. Additivity of displacements makes
\[
 c(x,y)=\bigl(C_1(z(x,y)),\ldots,C_k(z(x,y))\bigr)\in\Z^k
\]
a cocycle. It defines a trace-preserving action $\gamma$ of $\mathbb T^k$ by
\[
 (\gamma_{\zeta}f)(x,y)=\prod_{j=1}^k\zeta_j^{C_j(z(x,y))}f(x,y).
\]
This is the cocycle multiplication action of \cite[Prop.~2.7]{FM}; it fixes $A$ pointwise and commutes with $\vartheta_L$. Averaging over $\mathbb T^k$ retains precisely the kernels supported on $c=0$, so
\[
 M_L^{\gamma}=L\bigl(E(L\cap\textstyle\bigcap_j\ker C_j)\bigr).
\]
Lemma~\ref{lem:charges} therefore says that $(M_L,A,\vartheta_L)$ is isomorphic to $(M_L^{\gamma},A,\vartheta_L|_{M_L^{\gamma}})$ as a tracial algebra with Cartan subalgebra and automorphism. The isomorphism carries $A$ onto itself, but need not fix it pointwise. Composing with the inclusion gives a unital trace-preserving endomorphism of $M_L$ commuting with $\vartheta_L$. When the fixed-point algebra is proper, this is not an automorphism of the ambient $M_L$.

For nontrivial finite $p$, impose all letter counts and put $N_p=L(E_{\rm sym}(p))\subset R_p$. Corollary~\ref{cor:product} gives
\[
 (R_p,D_p,\theta_p)\simeq(N_p,D_p,\theta_p|_{N_p}).
\]
Here $N_p$ is the fixed-point algebra of the letter-count torus action just described. It is again the hyperfinite II$_1$ factor, since the finite-permutation relation is ergodic and hyperfinite. This is the precise algebraic meaning of using an automorphism of the classical Bernoulli space commuting with the shift to replace the equal-product relation by the finite-permutation relation. Such a space automorphism need not preserve the original relation, and hence need not extend to an automorphism of the original ambient relation algebra.

The other assertion of Corollary~\ref{cor:product} becomes
\[
 (R_{a\otimes b},D_{a\otimes b},\theta_{a\otimes b})
 \simeq
 (R_a\,\overline\otimes\,R_b,D_a\,\overline\otimes\,D_b,
       \theta_a\otimes\theta_b).
\]
On the common product probability space, $\Rr_a\times\Rr_b\subset\Rr_{a\otimes b}$, so the right-hand algebra is naturally a subalgebra of the left-hand one. In product-state language, this compares the centralizer of a tensor product state with the tensor product of its centralizers. Equality of the joint product weights can allow cancellation between the two coordinates; the extra integer equations require equality separately. The corollary identifies the resulting dynamical Cartan pairs by an isomorphism, rather than asserting that their natural inclusion is equality.

\subsection{Stabilization, extraction, and the binary clock}
Write $R_4=R_{u_4}$, $D_4=D_{u_4}$, $\theta_4=\theta_{u_4}$, and $A_W=L^\infty(W)$. Let $\rho$ be induced on $A_W$ by $w\mapsto w+1$. For finite or countable bases $p,q$ with $0<H(p)=H(q)<\infty$, Theorem~\ref{th:stabilized} translates into an isomorphism
\[
 \begin{split}
 &(R_p\,\overline\otimes\,R_4\,\overline\otimes\,A_W,
   D_p\,\overline\otimes\,D_4\,\overline\otimes\,A_W,
   \theta_p\otimes\theta_4\otimes\rho)\\
 &\hspace{12mm}\simeq
 (R_q\,\overline\otimes\,R_4\,\overline\otimes\,A_W,
   D_q\,\overline\otimes\,D_4\,\overline\otimes\,A_W,
   \theta_q\otimes\theta_4\otimes\rho),
 \end{split}
\]
fixing the common center $A_W$ pointwise. The equality relation on $W$ contributes the abelian algebra $A_W$; it does not contribute an odometer crossed product. Thus this intermediate step concerns finite algebras with diffuse center.

The relative product decompositions in Lemma~\ref{lem:extract} become tensor decompositions in each fiber over $W$, assembled as direct integrals over the common central algebra $A_W$. For a fixed packet label $C$, the full relation on its $K(C)$ uniform ranks gives $M_{K(C)}(\mathbb C)$ with normalized trace. Variable packet sizes alone do not give a global tensor factor. Sparse corrections first give isomorphisms onto the specified fixed-point subalgebras; relocation then gives the exact product relations whose algebras are the required tensor products. In the limit, the finite-support product relation corresponds, fiber by fiber, to the infinite tensor product of the extracted algebras with their product trace, together with the retained auxiliary algebra as a tensor factor. Lemma~\ref{lem:certified-limit} ensures that the resulting map is an isomorphism of the full relation algebras, rather than only an embedding of the extracted part.

Write $(R_2,D_2,\theta_2)=(R_{u_2},D_{u_2},\theta_{u_2})$. Lemma~\ref{lem:clock} identifies this triple with
\[
 \bigl(L(\mathcal C),L^\infty(Y\times W),\widehat T\bigr),
 \qquad T(y,w)=(Sy,w+y_0).
\]
Although the probability space here is a product, its relation $\mathcal C$ couples the binary row to integer changes of phase. In particular $L(\mathcal C)\simeq R_2$ is a factor, not a tensor product having $A_W$ in its center. This coupling is what permits the active-site reindexing to remove the diffuse central parameter. Proposition~\ref{prop:unclock} consequently gives a Cartan-preserving conjugacy
\[
 (R_p\,\overline\otimes\,R_4,\theta_p\otimes\theta_4)
 \simeq (R_q\,\overline\otimes\,R_4,\theta_q\otimes\theta_4).
\]

\subsection{Uniform factors, tensor powers, and descent}
For a nontrivial finite base $p$ and an integer $D\ge2$, let $Z$ be the residual system of Lemma~\ref{lem:split}, write $M_Z=L(\mathcal E_Z)$ and $A_Z=L^\infty(Z)$, and denote its induced automorphism by $\zeta$. That lemma gives
\[
 (R_p^{\overline\otimes n},D_p^{\overline\otimes n},\theta_p^{\otimes n})
 \simeq
 (R_{u_D}\,\overline\otimes\,M_Z,D_{u_D}\,\overline\otimes\,A_Z,
   \theta_{u_D}\otimes\zeta).
\]
The algebra $M_Z$ is finite, and its center is trivial because the left-hand algebra is a factor. Thus the uniform tensor factor used in the proof is actually present; no cancellation of an arbitrary common factor is assumed. Retaining this factor while replacing the other tensor factors gives conjugacy of sufficiently large tensor powers. Here $\theta_p^{\otimes n}$ denotes a tensor power, not the iterate $\theta_p^n$.

The synchronized tilings and type-row conjugacies of Section~\ref{sec:descent} then reconstruct the unit-translation dynamics, giving the conjugacy of $(R_p,D_p,\theta_p)$ with $(R_q,D_q,\theta_q)$. All resulting relation-algebra isomorphisms preserve the traces and the Cartan subalgebras. This yields the implication $(1)\Rightarrow(3)$ in Theorem~\ref{th:main}; its stronger coordinate statement is assertion (2). The converse follows from Connes--St{\o}rmer entropy. No extension of this conjugacy to the ambient product-state algebras $\mathcal M_p,\mathcal M_q$ is asserted. The implication from (3) to the finitary assertion (2) uses this entropy criterion and the construction; it does not follow from Cartan preservation alone.

\section{Generalization to Markov shifts}\label{sec:markov}

In this section we generalize the classification in Theorem~\ref{th:main} 
from Bernoulli shifts to finite mixing Markov shifts of positive entropy: the associated automorphisms of the hyperfinite II$_1$ factor are classified up to conjugacy by their entropy rates, and each of them is conjugate to a Connes--St{\o}rmer Bernoulli shift. As in Theorem~\ref{th:main}, the conjugacy of the underlying classical shifts can be taken finitary. 
The ideas and techniques used in the proof of Theorem~\ref{th:main} extend in a rather straightforward manner to this more general case, 
so we only give a sketch of the proof, emphasizing the places where the arguments are similar to, and where they differ from, those in Sections~\ref{sec:lattice}--\ref{sec:descent}.

Let $V$ and $E$ be finite sets of vertices and edges, with $s(e),t(e)\in V$ the source and the target of $e\in E$ (parallel edges are distinct symbols). Let $\mathbf q=(q_e)_{e\in E}$ be positive weights with $\sum_{s(e)=v}q_e=1$ for every $v$, such that the transition matrix $\bigl(\sum_{s(e)=v,\,t(e)=w}q_e\bigr)_{v,w\in V}$ is primitive, and let $\pi$ be its stationary probability vector. On the space $X_{\mathbf q}$ of compatible bilateral edge paths let $\mu_{\mathbf q}$ be the stationary Markov measure, which gives a compatible path $e_0\cdots e_{n-1}$ at positions $0,\ldots,n-1$ the probability $\pi_{s(e_0)}\prod_iq_{e_i}$, and let $S_{\mathbf q}$ be the shift. Its entropy rate is
\[
 h(\mathbf q)=-\sum_{e\in E}\pi_{s(e)}q_e\log q_e .
\]
Exactly as in the introduction, define $\Rr_{\mathbf q}$ by
\[
 x\mathrel{\Rr_{\mathbf q}}x'
 \quad\Longleftrightarrow\quad
 \exists\text{ finite interval } I\subset\Z:\quad
 x_{I^c}=x'_{I^c},\qquad
 \prod_{i\in I}q_{x_i}=\prod_{i\in I}q_{x'_i}.
\]
The common exterior fixes both endpoint states, so the product condition says precisely that the finite substitution has Radon--Nikodym derivative one. Put $D_{\mathbf q}=L^\infty(X_{\mathbf q},\mu_{\mathbf q})\subset R_{\mathbf q}=L(\Rr_{\mathbf q})$, and let $\alpha_{\mathbf q}$ be the trace-preserving automorphism of $R_{\mathbf q}$ induced by $S_{\mathbf q}$. When the graph has a single vertex, these are the objects $D_p\subset R_p$, $\theta_p$ of the introduction.

\begin{theorem}\label{th:markov}
For finite primitive edge-Markov laws $\mathbf q,\mathbf q'$ of positive entropy, the following conditions are equivalent.
\begin{enumerate}
\item $h(\mathbf q)=h(\mathbf q')$.
\item There is a finitary measure-space isomorphism $F:X_{\mathbf q}\to X_{\mathbf q'}$ such that $FS_{\mathbf q}=S_{\mathbf q'}F$ and $(F\times F)(\Rr_{\mathbf q})=\Rr_{\mathbf q'}$ on invariant conull sets.
\item $\alpha_{\mathbf q}$ and $\alpha_{\mathbf q'}$ are conjugate.
\end{enumerate}
Moreover, $R_{\mathbf q}$ is the hyperfinite $\mathrm{II}_1$ factor, $D_{\mathbf q}$ is a Cartan subalgebra of it, $h_{\rm CS}(\alpha_{\mathbf q})=h(\mathbf q)$, and for every finite probability vector $p$ with $H(p)=h(\mathbf q)$,
\[
 (R_{\mathbf q},D_{\mathbf q},\alpha_{\mathbf q})\simeq(R_p,D_p,\theta_p),
\]
by an isomorphism induced by a finitary isomorphism of $(X_{\mathbf q},\mu_{\mathbf q},S_{\mathbf q},\Rr_{\mathbf q})$ onto $\Psys(p)$.
\end{theorem}

Passing to an overlapping higher-block presentation includes all finite-memory mixing Markov laws in this statement. As in Section~\ref{sec:intro}, finitary means finitary in both directions.

\subsection*{Sketch of the proof}
The implications $(2)\Rightarrow(3)$ and, given the entropy formula, $(3)\Rightarrow(1)$ are obtained as for Theorem~\ref{th:main}. The main point is to construct, for $h(\mathbf q)>0$, a conjugacy of $(X_{\mathbf q},\mu_{\mathbf q},S_{\mathbf q},\Rr_{\mathbf q})$ with a system $\Psys(p)$, with $p$ a finite base. Theorem~\ref{th:main} then gives all finite bases of entropy $h(\mathbf q)$, hence $(1)\Rightarrow(2)$ and the displayed conjugacy; the latter and \cite[Th.~4]{CS} give $h_{\rm CS}(\alpha_{\mathbf q})=H(p)=h(\mathbf q)$. A Markov chain cut at the occurrences of a fixed symbol is a sequence of iid return words, so it is a stationary iid tiling \eqref{eq:palm} over a \emph{countable} alphabet $B$ of tiles with lengths $r_b$; this is the setting of Section~\ref{sec:lattice}, whose notation $F_B$, $E(L)$ we use. The construction has four steps. All the maps are finitary in both directions, in the tile-label and offset coordinates of Section~\ref{sec:lattice}; the only point where this requires a new argument is the limit in Step~1.

\smallskip\noindent\emph{Step 1: countably many integer constraints.}
Lemma~\ref{lem:charges} already allows a countable alphabet $B$, but imposes only finitely many equations. Here we need the following extension: \emph{if $P\le F_B$ is a pure subgroup of $\Z^{(B)}$ (that is, $nz\in P$, $n\ne0$, implies $z\in P$), there is a probability-space automorphism $\Theta_P$, finitary in both directions, commuting with unit translation and carrying $E(P)$ onto $E(0)$.} The group $F_B$ is pure, and so is the kernel $P\le F_B$ of any family of count homomorphisms and real-valued weight homomorphisms; thus $\Theta_P^{-1}\Theta_{F_B}$ carries $E(F_B)$ onto $E(P)$, i.e., any countable family of such equations can be imposed on the full relation $E(F_B)$.

To prove it, choose a free basis $(v_n)$ of $P$, with coordinate homomorphisms $c_n:P\to\Z$, and put $L_n=P\cap\bigcap_{i\le n}\ker c_i$. For countable $B$ a pure subgroup need not be a direct summand, so $c_n$ need not extend to an integer-valued homomorphism of $\Z^{(B)}$; but it extends to a homomorphism $\chi_n:\Z^{(B)}\to\Z_2$, by purity on finite sets of coordinates and compactness of $\Z_2^B$. The proof of Lemma~\ref{lem:charges} uses the charge, denoted $b$ there, only through the properties $b(L)\subset\Z$ and $b(v)=1$, with tile charges and phases in $\Z_\ell$. It therefore applies verbatim with $\ell=2$, $L=L_{n-1}$, $v=v_n$ and $\chi_n$ in place of $b$: the selected cells $M_nU_n^{2^m-1-t}V_n^t$ of levels $m\ge1$, $0\le t<2^m$, the two quotient maps with the same fibers, the reset recursion \eqref{eq:reset}, and the absorption of integer discrepancies via \eqref{eq:mart} give an automorphism $\delta_n$, finitary in both directions, carrying $E(L_{n-1})$ onto $E(L_{n-1}\cap\ker\chi_n)=E(L_n)$ and changing displacements only by multiples of $v_n$. In the same way as in Lemma~\ref{lem:sparse}(1),(3), the correction can be made sparse: lengthening the marker $M_n=d_1^{\varkappa_n}d_0$ makes the set of sites lying in markers and selected cells of intensity less than any prescribed $\eta_n$; $\delta_n^{\pm1}$ fix all other coordinates. Moreover, a finite edit in $E(L_{n-1})$ of zero $\chi_n$-charge which changes a single cell, ordinary in both configurations, is transmitted unchanged by $\delta_n$ and by $\delta_n^{-1}$: the charge of this cell does not change, so all phases and all parent differences remain the same. This is the case whenever the edit is contained in an interval which, in both configurations, meets no marker and no selected cell.

If $P$ has finite rank we are done; this includes the case of finite $B$. Otherwise $B$ is infinite, and one must pass to the limit of $\Phi_n=\delta_n\cdots\delta_1$; for this we coordinate the choices made at the different stages. Fix an enumeration of $B$ and four distinct tiles $d_0,d_1,f,f'$, with $f'$ preceding $f$ in the enumeration. At every stage use the same padding tile $d_0$ and marker tile $d_1$, the marker $M_n=d_1^{\varkappa_n}d_0$ with $(\varkappa_n)$ increasing and $\varkappa_n$ larger than the lengths of $U_n,V_n$, and write the lists $U_n,V_n$, between their paddings, in nondecreasing order of the enumeration. This ordering does not affect the proof of Lemma~\ref{lem:charges}, which uses only the count vectors, lengths and weights of the two lists and the fact that they begin and end with $d_0$. Then the two-tile word $\zeta=ff'$ does not occur in any selected cell of any stage, and no tile of an occurrence of $\zeta$ lies in such a cell, which begins with $d_1$ and ends with $d_0$. Since $\delta_n^{\pm1}$ only replace the contents of selected cells by lists of the same physical length, $x$ and all $\Phi_nx$ have the same occurrences of $\zeta$, at the same physical sites, and every selected cell of stage $n$ lies in a single \emph{$\zeta$-gap}, i.e., an interval of sites running from one occurrence of $\zeta$ to the next (both included), and has physical length at least $\varkappa_n$. The $\zeta$-gaps are finite almost surely. If the $\zeta$-gap containing a site $i$ is shorter than $\varkappa_{n+1}$, no selected cell of a stage $m>n$ contains $i$, so $(\Phi_mx)_i=(\Phi_nx)_i$ for all $m\ge n$. Hence the limit $\Phi$ exists coordinatewise, preserves measure, commutes with translation, and is finitary: a finite window determines the $\zeta$-gap of the origin, hence $n$, and $\Phi_n$ is a finite composition of finitary maps.

The inverse is handled by finite certificates, as in Lemma~\ref{lem:certified-limit} and the proof of Theorem~\ref{th:stabilized}. Fix summable $\epsilon_n>0$. Once the first $n$ stages are fixed, $\Phi_n^{-1}$ is finitary, so there are a finite window $I_n$ and a set $G_n$ of patterns on $I_n$, of total probability greater than $1-\epsilon_n$, such that on the cylinder of each pattern in $G_n$ the restriction $(\Phi_n^{-1}z)|_{[-n,n]}$ is almost surely constant. The marker length $\varkappa_{n+1}$ is chosen only after $I_n$ and after the finitely many intervals used at stage $n+1$ in the relation argument below, all of which depend only on the first $n$ stages. It is taken so large that it meets these finitely many requirements simultaneously, one of them being that every $\zeta$-gap meeting $I_n$ is shorter than $\varkappa_{n+1}$ except with probability $\epsilon_n$. Since $\Phi_nx$ has the law and the $\zeta$-gaps of $x$, the Borel--Cantelli lemma gives, for almost every $x$ and all large $n$, that $\Phi x=\Phi_nx$ on $I_n$ and that $(\Phi_nx)|_{I_n}\in G_n$, so that this restriction determines $x|_{[-n,n]}$. As $\Phi x$ has the same $\zeta$-gaps as $x$, both conditions are read off a finite window of $\Phi x$: the pattern of $\Phi x$ on the union of the $\zeta$-gaps meeting $I_n$ is a finite cylinder condition implying the value of $x_0$. Hence $\Phi$ is injective on a conull set and, by the Borel inverse theorem and equality of the laws, has a finitary inverse $\Psi$; the same argument shows that $\Phi_n^{-1}\to\Psi$ coordinatewise.

It remains to identify the relations. As in Lemma~\ref{lem:certified-limit}, this requires separate control of the images of the relation generators; here it is obtained in measure. Fix countable families of involutions $(g_j)$, $(g'_j)$ generating $E(P)$ and $E(0)$, each exchanging two fixed finite lists of tiles at a fixed position. Thus the displacements of $g_j$ are $0$ and $\pm z_j$, for a fixed $z_j\in P$. Let $n$ be larger than the indices of the basis vectors occurring in $z_j$. Then the displacements of $\Phi_{n-1}g_j\Phi_{n-1}^{-1}$ lie in $L_{n-1}\cap{\rm span}_\Z(v_1,\ldots,v_{n-1})=0$, so this map and $g'_j$ have graphs in $E(0)\subset E(L_n)$. At stage $n$ consider only the finitely many such maps with $j\le n$. Off a set of small measure, each of them agrees with a map that reads and edits only a fixed finite interval. Off a further set of measure at most $2\eta_n$ times its length, this interval meets no marker and no selected cell of stage $n$, either in the given configuration or in its image. Then $\delta_n^{\pm1}$ do not change the coordinates in this interval, so the map makes the same edit before and after $\delta_n^{\pm1}$ is applied, and this edit is transmitted unchanged. Taking the errors of approximation summable, and then $\varkappa_n$, hence $\eta_n^{-1}$, large relative to these intervals, we obtain a summable bound for the measure of the set where one of these maps fails to commute with $\delta_n$. Hence $\Phi_ng_j\Phi_n^{-1}x$ and $\Phi_n^{-1}g'_j\Phi_nx$ are eventually fixed configurations. By the coordinatewise convergence $\Phi_n\to\Phi$, $\Phi_n^{-1}\to\Psi$, which gives strong convergence of the associated operators on $L^2$, these limits are $\Phi g_j\Psi x$ and $\Psi g'_j\Phi x$. The displacement of $\Phi_ng_j\Phi_n^{-1}x$ from $x$ lies in $L_n\cap{\rm span}_\Z(v_1,\ldots,v_n)=0$ for all large $n$, so the first limit is $E(0)$-related to $x$; the second is $E(P)$-related to $x$. Thus $\Theta_P=\Phi$ carries $E(P)$ onto $E(0)$, on invariant conull sets.

\smallskip\noindent\emph{Step 2: tilings with a common renewal law.}
The second ingredient compares two labellings of the same unlabelled tiling.

\begin{proposition}\label{prop:renewal}
Let $(c_t)$ be a positive probability law on a finite or countable set of types, with lengths $r_t\ge1$ such that $\sum_tc_tr_t<\infty$, and let $a_t,b_t$ be finite conditional label laws with
\[
 \sum_tc_tH(a_t)=\sum_tc_tH(b_t)<\infty .
\]
Then the stationary iid tilings with tile weights $c_ta_t(u)$, respectively $c_tb_t(u)$, and lengths $r_t$ are isomorphic by a probability-space isomorphism, finitary in both directions, commuting with unit translation and identifying their full equal-length, equal-product finite-edit relations.
\end{proposition}

When $H(a_t)=H(b_t)$ for every $t$, this is the countable-type form of Lemma~\ref{lem:rooftypes}, with the same proof: by Step~1 impose every type count and the conditional weight equation within every type (now countably many equations, in place of Lemma~\ref{lem:charges}); conditional on the unlabelled tiling the type rows are independent iid rows, to which Theorem~\ref{th:main} applies row by row (for zero entropy both laws are point masses). A queried physical coordinate involves a single row, and a finite window of that row is found by a finite physical search, so the map is finitary in both directions.

In general, the mean entropies agree while not all $H(a_t)-H(b_t)$ vanish, so there are types $t_+,t_-$ with $H(a_{t_+})>H(b_{t_+})$ and $H(a_{t_-})<H(b_{t_-})$. Regroup the tiling into cells ending at the successive occurrences of the unbordered type word $t_+t_-$, in the same way as in the marker parsings of Lemma~\ref{lem:charges} and Lemma~\ref{lem:parse}. The cell types $\sigma$ form a countable iid alphabet with weights $\gamma_\sigma=\prod_{t\in\sigma}c_t$, lengths $\sum_{t\in\sigma}r_t$, and label laws $a_\sigma=\bigotimes_{t\in\sigma}a_t$, $b_\sigma=\bigotimes_{t\in\sigma}b_t$ of positive entropy; by Wald's identity the mean length is finite and $\sum_\sigma\gamma_\sigma H(a_\sigma)=\sum_\sigma\gamma_\sigma H(b_\sigma)<\infty$. Regrouping is finitary and identifies the relations, since tile weights multiply. There are infinitely many surplus types ($H(a_\sigma)>H(b_\sigma)$) and infinitely many deficit types ($H(a_\sigma)<H(b_\sigma)$), for example the cells $t_+^{\,i}t_-$ and $t_-^{\,i}t_+t_-$, respectively, for all sufficiently large $i$. List their entropy masses $\gamma_\sigma|H(a_\sigma)-H(b_\sigma)|$ as consecutive intervals in two partitions of the same interval $[0,D)$, and for each overlapping pair $\omega=(\sigma,\sigma')$, with $\sigma$ surplus and $\sigma'$ deficit, let $m_\omega>0$ be the length of the overlap. Since both lists are infinite, every type belongs to only finitely many such pairs. Choose a finite law $p_\omega$ with $H(p_\omega)=m_\omega/\gamma_{\sigma'}$.

Using the equal-entropy case, replace the conditional laws by ones of the same entropy with the following structure. At a surplus cell $\sigma$ the source label consists of a residual label, independent coins $C_\omega$ with success probabilities $s_\omega=\gamma_{\sigma'}/(N_\omega\gamma_\sigma)$ for the finitely many pairs $\omega\ni\sigma$, and $N_\omega$ independent $p_\omega$-labels whenever $C_\omega=1$; the target label consists of the residual label and the coins only. Here the integers $N_\omega$ are taken so large that $s_\omega<1$ and $\sum_{\omega\ni\sigma}H(s_\omega,1-s_\omega)<H(b_\sigma)$, and the residual law has the complementary entropy $H(b_\sigma)-\sum_{\omega\ni\sigma}H(s_\omega,1-s_\omega)$. At a deficit cell $\sigma'$ both sides carry an $a_{\sigma'}$-label and the target carries in addition one $p_\omega$-label for each $\omega\ni\sigma'$. At a cell with $H(a_\sigma)=H(b_\sigma)$ both sides carry an $a_\sigma$-label. The entropies match: $H(b_\sigma)+\sum_{\omega\ni\sigma}s_\omega N_\omega H(p_\omega)=H(a_\sigma)$ and $H(a_{\sigma'})+\sum_{\omega\ni\sigma'}H(p_\omega)=H(b_{\sigma'})$. The two models now have the same retained tiling (cell types, residual labels, coins, $a_{\sigma'}$-labels), and differ only in the location of the independent $p_\omega$-labels, whose source and target slots have the same intensity, as $\gamma_\sigma s_\omega N_\omega=\gamma_{\sigma'}$. Move these labels by the ordered matching of Lemma~\ref{lem:match}, separately for each $\omega$, in the same way as in Lemma~\ref{lem:relocate}. This preserves the conditional product laws. Each tile has only finitely many slots and each partner is found by a finite search, so the map is finitary in both directions. To identify the relations, first impose by Step~1, on both sides, preservation of the number of cells of each type with each value of its coins. The coins have to be included, since the source slots of $\omega$ exist only where $C_\omega=1$. A restricted finite edit then has zero total increment of the source slots and of the target slots, for each of the finitely many affected $\omega$. So by Lemma~\ref{lem:match} only finitely many matched pairs change, and the product of the weights of the moved labels is the same at both ends of the matching. Finally undo the correction on the target side, as in Lemma~\ref{lem:rooftypes}.

\smallskip\noindent\emph{Step 3: renewal presentations.}
Let $X$ be a stationary ergodic finite-alphabet process with a renewal symbol $\rho$, i.e., $\Prob(X_0=\rho)>0$ and past and future are conditionally independent given $X_0=\rho$. Its return words to $\rho$ form a stationary iid tiling with type the return time $n$, law $(c_n)$ of finite mean, length $n$, and finite conditional word laws $a_n$. On the invariant conull set where $\rho$ recurs in both directions and every return word has positive probability, parsing and concatenation are finitary, as in Lemma~\ref{lem:parse}. They identify the full equal-length, equal-product relation of the tiling with the following \emph{intrinsic relation} of $X$: two points are related if they differ in finitely many coordinates and, for some finite interval $I_0\subset\Z$ and all finite intervals $I\supset I_0$, their cylinders on $I$ have the same probability. Indeed, the probability of a cylinder factorizes at the occurrences of $\rho$. So if $I$ contains common occurrences of $\rho$ on both sides of the change, the ratio of the two probabilities is the ratio of the products of the weights of the return words. The definition does not mention the renewal symbol, and the relation is preserved by invertible overlapping higher-block presentations. Moreover,
\[
 h(X)=\frac{H(c)+\sum_nc_nH(a_n)}{\sum_nnc_n},
\]
with all terms finite. Consequently, by Proposition~\ref{prop:renewal}, \emph{two such processes with the same law of the renewal indicator and the same entropy are conjugate by a finitary isomorphism identifying these relations.} Without the relations this is the marker-filler method of Keane and Smorodinsky \cite{KS}, \cite{KSMarkov} (see also \cite[Th.~3.2]{MS}).

\smallskip\noindent\emph{Step 4: a bridge from Markov to Bernoulli.}
Let $X$ be the edge process of $\mathbf q$, a mixing finite Markov chain of entropy $h=h(\mathbf q)>0$; its intrinsic relation is $\Rr_{\mathbf q}$. A finite-state version of the construction in the proof of \cite[Prop.~2.2]{Spinka} (see also \cite{KSMarkov}) gives an integer $k\ge1$, a finite-alphabet process $Y$ with two renewal symbols $\mathsf N,\mathsf M$, and an iid process $Z$ with finite base, all of entropy $h$, such that the indicator of $\mathsf N$ in $Y$ has the law of the indicator of a word $w$ of length $k+1$ in $X$, and the indicator of $\mathsf M$ in $Y$ has the law of the indicator of the word $0^k1$ in $Z$. To describe the two symbols, choose a state $\rho$ of $X$, i.e., an edge, which is avoided by some cycle of the graph. It exists since $h>0$: there are then two distinct simple cycles, and one takes an edge of the first which is not on the second. For all large $k$ the state $\rho$ is reached from every state in exactly $k$ steps with positive probability, and there is a word $w$ of $X$ of length $k+1$ avoiding $\rho$. The symbol $\mathsf N$ marks the sites where an occurrence of $w$ ends. The symbol $\mathsf M$ marks the sites $i$ such that $X_i=\rho$, an occurrence of $0^k1$ in an independent Bernoulli row ends at $i$, and an independent coin of success probability $\lambda/\Prob(X_i=\rho\mid X_{i-k})$ succeeds, where $\lambda=\min_{e\in E}\Prob(X_k=\rho\mid X_0=e)>0$. By this thinning the probability of $\mathsf M$ at $i$, conditional on $X$ up to time $i-k$ and on the Bernoulli row and the coins before time $i-k$, is constant, equal to $\lambda$ times the probability of $0^k1$ in the row. Also, two occurrences of $\mathsf M$ are more than $k$ sites apart. Hence the indicator of $\mathsf M$ has the law of the indicator of an unbordered word of length $k+1$ in an iid row. Both are renewal symbols of the process of these two markers, hence also of $Y$, whose remaining sites will carry independent labels. Indeed, $w$ avoids $\rho$, so no $\mathsf N$ occurs at an $\mathsf M$ or at the $k$ sites after it, and no $\mathsf M$ occurs at an $\mathsf N$ or at the $k$ sites before it. Thus an occurrence of $w$ which ends after an $\mathsf M$ also begins after it, and the parts of the Bernoulli row read before and after an $\mathsf N$ or an $\mathsf M$ are disjoint. The claim now follows from the Markov property of $X$.

The word $w$ is taken rare, and then the Bernoulli row sparse, so that the process of the two markers has entropy less than $h$ and $\mathsf M$ has small probability. The remaining sites of $Y$ carry independent labels of a finite law, and the base of $Z$, in which $0^k1$ has the probability of $\mathsf M$, is completed by splitting its remaining mass, in both cases chosen to bring the entropy up to $h$, as for the intermediate base $r$ in Section~\ref{sec:descent}. Since $w$ and $0^k1$ are renewal symbols of the $(k+1)$-block presentations of $X$ and $Z$, two applications of Step~3 give
\[
 (X_{\mathbf q},\mu_{\mathbf q},S_{\mathbf q},\Rr_{\mathbf q})\fin Y\fin\Psys(p_Z),
\]
where $Y$ carries its intrinsic relation, computed from either renewal symbol, and $p_Z$ is the base of $Z$. The higher-block presentations are finitary in both directions as well. This is the required finitary conjugacy with a finite-base Bernoulli system, which completes the sketch.

\section{Generalization to countable amenable groups}\label{sec:amenable}

Recall that the Connes-St{\o}rmer entropy for a single automorphism on a tracial von Neumann algebra $(M, \tau)$ 
has been extended by Kawahigashi in  \cite{Kawahigashi} to a notion of entropy for an action $\sigma$ of  an amenable group $G$ on $(M,\tau)$, 
in a way that  for $G=\mathbb Z$ it coincides with the Connes-St{\o}rmer entropy, and for $(M,\tau)$ commutative it coincides with 
the notion of entropy of $\sigma$ considered in \cite{Kieffer}, \cite{OW87}. Also, the Connes-St{\o}rmer Bernoulli shifts on the hyperfinite II$_1$ factor were 
generalized to actions of arbitrary countable groups $G$ on $R$ in \cite{Kawahigashi}, \cite{PopaRigidity}. 

We prove in this section that given  any countably infinite amenable group $G$, 
two actions of $G$ on $R$ by Connes--St{\o}rmer Bernoulli shifts with same entropy are conjugate. 
This result generalizes Theorem~\ref{th:main}, because one can 
view the Connes--St{\o}rmer Bernoulli actions of $G$ on $R$ as Bernoulli $G$-actions on the probability space that preserve the equal weights equivalence relations, 
and we obtain a conjugacy of the $G$-actions that preserves this equivalence relation and  is finitary in both directions, which in the case $G=\mathbb Z$ amounts to Theorem~\ref{th:main}. 
The result also strengthens \cite{OW87} and, for amenable $G$, the finitary isomorphism theorem of Seward \cite[Th.~4.3]{Seward}: besides being a finitary conjugacy of the Bernoulli $G$-actions, as in \cite{Seward}, it carries the equal-weights equivalence relations one onto the other. 

The proof follows exactly the same ideas and techniques as in the case $G=\mathbb Z$ of Theorem~\ref{th:main}. We only sketch the arguments, emphasizing the similarities and differences with the case $G=\mathbb Z$. 

From now on,  $G$ denotes a countably infinite group with identity $e$, and $p,q$ are finite bases on alphabets $A,B$ with at least two letters each. Let $G$ act on $(A^G,p^G)$ by left translation, $(gx)_h=x_{g^{-1}h}$. Write $\Rr_p^G$ for the relation of pairs agreeing off a finite set $I\subset G$ and satisfying $\prod_{g\in I}p_{x_g}=\prod_{g\in I}p_{x'_g}$. It is invariant under translation, so $G$ acts on $R_p^G=L(\Rr_p^G)$, leaving $D_p^G=L^\infty(A^G,p^G)$ invariant; this is the Connes--St{\o}rmer action $\sigma_p^G$. A $G$-equivariant map between such spaces is \emph{finitary} if, on a conull set, its output at $e$, hence at every site, is determined by the input on a finite subset of $G$ depending on the input.

\begin{theorem}\label{th:amenable}
Let $G$ be countably infinite and amenable. If $H(p)=H(q)$, there is a $G$-equivariant measure-space isomorphism from $(A^G,p^G)$ to $(B^G,q^G)$ carrying $\Rr_p^G$ onto $\Rr_q^G$ on invariant conull sets. This isomorphism can be chosen finitary in both directions. In particular the associated Connes--St{\o}rmer $G$-actions $\sigma_p^G,\sigma_q^G$ are conjugate by an isomorphism carrying the canonical Cartan subalgebras $D_p^G,D_q^G$ onto one another.
\end{theorem}

Conversely, if $\sigma_p^G$ and $\sigma_q^G$ are conjugate then $H(p)=H(q)$, by the entropy formula \cite[Prop.~15]{Kawahigashi}. 
So for amenable $G$ the entropy of the base is a complete invariant, as for $G=\Z$.

\subsection*{Sketch of the proof}
We want to read the labels of a configuration in a single row, along an order of type $\Z$ on $G$, and to apply Theorem~\ref{th:main} to this row, as in Lemma~\ref{lem:rooftypes} (cf.\ \cite[Section~6]{MS}). The order is computed from a \emph{marker process}: a finite-valued equivariant factor $\omega=\omega(x)$, computed finitarily from $x$, which has the same law on both sides, is kept by the conjugacy, and changes at finitely many sites under a finite change of $x$. Two points require care: editing the markers may change the order of the row, and it may change the number of labels between two common endpoints. So we make the order stable under finite edits, and we first impose preservation of the marker counts, as in Lemma~\ref{lem:charges}. We describe these two steps and the reading of the row for a general marker process, and then the marker processes used.

\begin{lemma}[Orders from parent maps]\label{am:order}
For $n\ge1$ let $Q_n\subset G$ be finite and let $\pi_n:G\to G$ satisfy $\pi_n(g)\in gQ_n$. Put $\pi_{m,n}=\pi_n\circ\cdots\circ\pi_m$ for $m\le n$ and $\pi_{m,m-1}={\rm id}$, and assume that
\begin{equation}\label{am:coal}
 \text{for all }g,h\in G\text{ and }m\ge1\text{ there is }n\ge m\text{ with }\pi_{m,n}(g)=\pi_{m,n}(h).
\end{equation}
Let $T_0(c)=\{c\}$ and let $T_n(c)=\pi_{1,n}^{-1}(c)$ be ordered by concatenating the lists $T_{n-1}(c')$, $\pi_n(c')=c$, in the order of the elements $c^{-1}c'$ in a fixed enumeration of $G$. Then the lists $T_n(c)$ are finite, their orders are compatible, and they define a linear order on $G$ with finite intervals in which every $T_n(c)$ is an interval. If $(\pi'_n)$ is a second such sequence, with $\pi'_n=\pi_n$ for $n\ge n_0$ and $\pi'_n=\pi_n$ off a finite set for $n<n_0$, there are $N$ and $c_*$ such that $T_N(c_*)=T'_N(c_*)$ as sets and the two orders coincide on every pair not contained in this set.
\end{lemma}
\begin{proof}
Since $\pi_n(c')=c$ forces $c'\in cQ_n^{-1}$, we have $T_n(c)\subset cQ_n^{-1}\cdots Q_1^{-1}$, and $T_{n-1}(c')$ is an interval of $T_n(\pi_n(c'))$ with the same order. By \eqref{am:coal} for $m=1$ any two elements lie in a common list. This proves the first assertion. For the second, let $K$ be the set of $g$ with $\pi_{1,m}(g)\ne\pi'_{1,m}(g)$ for some $m<n_0$. It is finite: at the first such $m$ the point $\pi_{1,m-1}(g)$ lies in the finite set where $\pi_m\ne\pi'_m$, and lists are finite. Put $K'=\pi_{1,n_0-1}(K)\cup\pi'_{1,n_0-1}(K)$. For $c\notin K'$ no element of $T_{n_0-1}(c)$ or $T'_{n_0-1}(c)$ lies in $K$, so these two lists coincide, with their orders. By \eqref{am:coal} for $m=n_0$ the finitely many points of $K'$ have a common image $c_*$ under some $\pi_{n_0,N}=\pi'_{n_0,N}$. This is where \eqref{am:coal} is needed from every starting level. Every list of level $N$ other than that of $c_*$ is a concatenation of unchanged lists by unchanged parent maps. The lists of level $N$ partition $G$, so $T_N(c_*)=T'_N(c_*)$, and the parent maps above level $N$ coincide.
\end{proof}

\smallskip\noindent\emph{An order stable under finite edits.}
Let $\omega$ be a marker process and let $\xi_n\in\{0,1\}^G$, $n\ge1$, be sparse fields such that $\xi_n(g)$ is a fixed function of $\omega$ on $gJ_n$, for a finite window $J_n\subset G$, with $\Prob(\xi_n(g)=1)=\epsilon_n$, $\sum_n|J_n|\epsilon_n<\infty$, and such that $G$ acts essentially freely on the law of $\xi_n$.

From these fields we construct an equivariant order $\prec_\omega$ of type $\Z$ on $G$ in which a finite edit permutes only one finite interval. Fix an enumeration $g_1,g_2,\ldots$ of $G$ and define parent maps as in Lemma~\ref{am:order} by induction. Given $Q_m$ for $m<n$, the finite set $I_n=\bigcup_{i,m\le n}g_iQ_m\cdots Q_{n-1}$ (an empty product being $\{e\}$) contains every possible current ancestor $\pi_{m,n-1}(g_i)$ of the first $n$ sites, including ancestors started at intermediate levels. Since $G$ is amenable, the orbit relation of $G$ on the law of $\xi_n$ is hyperfinite \cite{OW,CFW}, so it has a finite subrelation for which the points $s^{-1}\xi_n$, $s\in I_n$, lie in a single class with probability greater than $1-2^{-n-1}$. Choose a Borel representative in each class. By freeness, the representative of the class of $\xi$ is $\rho(\xi)^{-1}\xi$ for a unique $\rho(\xi)\in G$, and $s\rho(s^{-1}\xi)$ is the same for all $s$ with $s^{-1}\xi$ in one class. The Borel map $\rho$ agrees, off a set of measure less than $2^{-n-1}/|I_n|$, with a map $\rho_n$ reading finitely many coordinates and having finite range $Q_n$. Put $\pi_n(g)=g\rho_n(g^{-1}\xi_n)$. This equivariant cylinder rule gives all the sites of $I_n$ the same parent with probability greater than $1-2^{-n}$. By Borel--Cantelli, \eqref{am:coal} holds almost surely, and Lemma~\ref{am:order} gives the order $\prec_\omega$. It is equivariant, since children are ordered by their displacements from the parent. An order with finite intervals has type $\Z$ unless it has an endpoint, and translation invariance excludes an endpoint: it would be an equivariant choice of a point of the infinite group $G$. For the same reason the sites of each type used below, which form a nonempty equivariant random subset of $G$, occur in both directions.

Now let $\omega,\omega'$ differ on a finite set. If $\xi_n(g)$ is not the same for the two, then for one of them $\xi_n(g)=1$ and the window $gJ_n$ contains an edited site. A given site lies in such an active window with probability at most $|J_n|\epsilon_n$, hence at only finitely many levels, by Borel--Cantelli. By the conventions of Section~\ref{sec:lattice} this holds, like \eqref{am:coal}, on a conull set saturated under $\Rr_p^G$, so on both sides of the edit. Thus the two fields $\xi_n$ agree everywhere for $n\ge n_0$, and differ at finitely many sites for $n<n_0$. This is why the rule of level $n$ reads $\xi_n$ only: the two sequences of parent maps are then related as in Lemma~\ref{am:order}, and the two orders coincide off a finite set which is an interval for both.

The order is finitary. Indeed the list of level $n$ containing a given site, with its order, is determined by $\pi_1,\ldots,\pi_n$ on a finite set depending only on $n$, hence by finitely many marker coordinates. Once this list contains the requested predecessors and successors of a specified type, convexity makes these neighbors permanent. Such a list is reached almost surely, by \eqref{am:coal} and since every type occurs in both directions. Thus the finite-window computations in both directions at the end of Lemma~\ref{lem:charges}, and those of Theorem~\ref{th:main} on a row read along $\prec_\omega$, use only finitely many coordinates of $G$.

\smallskip\noindent\emph{Balancing.}
In each case below $G$ is cut equivariantly into \emph{tiles} with finitely many labels: single sites with their letters, the tiles of Lemma~\ref{lem:parse} on cyclic cosets, or the cosets of a finite subgroup with their words up to translation. A finite edit has a displacement, its new-minus-old vector of label counts, and $\Rr_p^G$ is the relation $E(F)$ of the edits with displacement in the group $F$ of count vectors of total length zero and product weight one. For $L\le F$ and an integer homomorphism $C$ we impose $C=0$ by the two quotient maps of Lemma~\ref{lem:charges}, obtaining an equivariant automorphism of $(A^G,p^G)$, finitary in both directions, which carries $E(L)$ onto $E(L\cap\ker C)$. We describe the adaptation, since the order used for this correction must itself survive the substitutions defining those maps.

If $C(L)=0$ there is nothing to do. Otherwise take $v\in L$, $b=C/d$ and the prime $\ell$ as in that lemma, and write tile lists with count vectors $v_+,v_-$ as two equal-weight words $U,V$ on a finite patch $Y\subset G$. For cyclic cosets $Y$ is a segment of one coset, and we include unchanged synchronizing words on either side, as in Lemma~\ref{lem:parse}; for finite cosets $Y$ is a union of cosets. Replacing $U$ by $V$ on a translate $cY$ is then an edit of displacement $-v$, certified on the patch for every exterior. Fix also a third word $W\ne U,V$ on $Y$; if $Y$ is a single site, first add to it a second site on which $U$ and $V$ agree.

To order the correction sites, fix letters $a\ne a'$ of $A$ and a finite shape $S\subset G$ larger than the patch and with trivial translation stabilizer, and let the \emph{pattern field} mark the sites $g$ such that $x$ is constant equal to $a$ on $gS$. Put $\widehat Y=YS^{-1}S$, which contains every window $gS$ meeting $Y$. A site $c$ is a \emph{center} if $x$ carries $U$, $V$ or $W$ on $cY$ and the letter $a'$ on the collar $c(\widehat Y\setminus Y)$, if the pattern occurs at $cf_0$, for a fixed offset $f_0$ far enough away to leave the patch and collar free, and if it does not occur at $ckf_0$ for the finitely many $k\ne e$ such that $k\widehat Y$ meets $\widehat Y$. The last requirement makes the regions $c\widehat Y$ of distinct centers disjoint. Centers occur with positive probability, since $kf_0S\ne f_0S$ for $k\ne e$. A window meeting the patch of a center is larger than the patch, so it meets the collar and is not constant equal to $a$. Hence switching the word at a center preserves the entire pattern field, and with it the set of centers. Consequently, conditional on the set of centers and the configuration off their patches, the words at the centers are independent, with $U$ and $V$ equally likely: replacing them at finitely many centers fixes these data and multiplies the measure by the ratio of the weights. For the sparse fields of the preceding step, applied to the pattern field, require the pattern to be absent at the root and present at $n$ translates $f_iS$, disjoint from $S$ and from each other. Their probabilities decrease exponentially and the root shape distinguishes the root: for $k\ne e$ we have $kgS\ne gS$, so the pattern can occur at $kg$ and at the $gf_i$ without occurring at $g$. Disjoint trials give freeness. Let $\prec$ be the resulting order.

Give every tile its charge $b(\cdot)\in d^{-1}\Z\subset\Z_\ell$ at its least site in this order, computing the tiles as if every center carrying $V$ carried $U$, and subtract $b(v)=1$ at each center carrying $V$. The centers carrying $W$ play the role of the marker $M$ of Lemma~\ref{lem:charges}: a cell is an interval of the row $(G,\prec)$ from one such center to the next. It is selected of level $n$ if it contains $\ell^n-1$ other centers, whose words read $U^{\ell^n-1-t}V^t$ in the order. Its charge is then $c_n-t$, where $c_n$ now depends on the cell but, like the cells, their levels and the charges of the ordinary cells, is determined by the retained data, namely everything but the coordinates $t$. In the order, the words at the centers form an iid row given the exterior. So conditional on the retained data the coordinates $t$ are independent uniforms, and every level recurs on both tails. As noted in the proof of Lemma~\ref{lem:sparse}, the quotient argument of Lemma~\ref{lem:charges} uses only these properties of a linearly ordered, locally finite cell system, and the fact that two related configurations have the same cells, in the same order and with the same charges, off a finite interval of the row. The latter holds by the stability of the order, since a finite edit changes the pattern field at finitely many sites and changes only finitely many tiles. Hence the reset formula \eqref{eq:reset}, the parent differences and the common-fiber argument apply without change. For an edit take common cell boundaries beyond the finite reordered interval and the changed cells. The two charge functions differ on a finite set and their difference has sum $b$ of the displacement. The quotient maps change displacements by multiples of $v$, and $b(L)\subset\Z$, $b(v)=1$. So on the common right tail the discrepancy, which is this sum for the output charges, is an integer. It obeys \eqref{eq:mart} and is absorbed. Conversely a zero total charge gives matching phases on both tails and a finite lift. Iteration imposes any finite list of the count and weight equations used here.

\smallskip\noindent\emph{Reading the rows.}
Let $\omega$ be a marker process with sparse fields as above. Suppose that $\omega$ determines finitely many types of slots, each placed at a site, and that given $\omega$ all the labels are independent, those of the slots of type $j$ having laws $a_j,b_j$ of equal entropy on the two sides. Suppose also that the relations have been balanced on both sides, so that they consist of the finite edits which preserve the number of slots of each type, the product of the label weights within each type and, possibly, some further counts depending on $\omega$ only, the same on both sides. We argue as in the proof of Lemma~\ref{lem:rooftypes}, reading the labels of type $j$ in the order $\prec_\omega$ of their slots. The order is a function of $\omega$, so given $\omega$ this row is iid of law $a_j$, whatever origin is chosen. Apply to it the conjugacy of Theorem~\ref{th:main} for $a_j,b_j$ (a relabeling for point masses) and write the image at the same slots, keeping $\omega$. Given $\omega$ the image rows are iid of laws $b_j$. Changing the origin translates the row, so the map commutes with $G$. For a related pair, take a finite interval of both orders containing the edit and the set where the orders differ. Equal counts align the slots of type $j$ on both exterior tails, so the two rows differ finitely. They have equal products, since permuting the labels of unchanged slots does not affect the products. So these rows are $\Rr_{a_j}$-related, their images are $\Rr_{b_j}$-related, and writing them back gives an edit in the balanced relation of the other side. The same argument applies to the inverse. Undo the balancing isomorphism on the target.

\smallskip\noindent\emph{A common atom.}
Suppose first that $p$ and $q$ have a common atom, of mass $\lambda$; this model case is not needed for the general one. Its occurrences give the same binary iid marker process on both sides. For the sparse fields require a one at the root and zeros at $n$ specified other sites, which has probability $\lambda(1-\lambda)^n$. The distinguished root gives this cylinder trivial translation stabilizer, and disjoint trials give essential freeness of its occurrence field. The slots are the remaining sites. Given the markers, their labels are iid with the conditional laws $p',q'$ of the other letters, of equal entropy by the chain rule $H(p)=h_2(\lambda)+(1-\lambda)H(p')$. Impose preservation of the marker count. Then an edit also preserves the number of complementary sites, and the factors $\lambda$ and $1-\lambda$ cancel in the product test, leaving exactly the equal-product condition for $p'$.

\smallskip\noindent\emph{Arbitrary finite bases.}
If $G$ contains an element $g_0$ of infinite order, use the common-word reduction of Section~\ref{sec:descent}: we may assume that $p$ and $q$ have nonconstant unbordered words of the same length $m$ and probability $\kappa$. The left cosets $g\langle g_0\rangle$ are permuted by $G$, and each is a row $i\mapsto x_{gg_0^i}$. Parse each of these oriented cyclic cosets by Lemma~\ref{lem:parse}, with $l=m$. The marker process is the unlabelled tiling, that is, the type and offset of the tile at each site. It has the same law on both sides and, by the synchronizing words, it changes at finitely many sites under a finite edit. Long tiles carry one free letter, of law $p$ or $q$, and short tiles carry an $m$-word conditioned to differ from the distinguished word. Each type has equal conditional entropy on the two sides, by the entropy decomposition of Section~\ref{sec:descent}. Runs of $n$ long tiles starting at the root give sparse fields of probability $\kappa^n/(m+\kappa)$. The renewal process with lengths $m,m+1$ is mixing on each coset and independent across cosets, giving free occurrence fields. Impose the two type counts and the conditional products within each type, as in Lemma~\ref{lem:rooftypes}. Read one global row for each type, placing each tile at its first site. This covers a swap between different cosets, because both sites participate in the global balance equations.

Otherwise $G$ is a torsion group, and by \cite[Lem.~3.1]{Seward} it has a finite subgroup $\Gamma$ with $|\Gamma|\ge5$, which we fix. By Seward's finite-base reduction \cite[Def.~2.1, Prop.~2.2]{Seward}, $p$ and $q$ are joined by a finite chain of bases of the same entropy such that for two consecutive bases, again denoted $p$ on $A$ and $q$ on $B$, there is a nonempty $\Gamma$-invariant set $P$ of words $w:\Gamma\to A\cap B$, each with trivial $\Gamma$-stabilizer and with identical weights $\prod_\gamma p_{w_\gamma}=\prod_\gamma q_{w_\gamma}$ on the two sides. Since $p$ and $q$ are finite, the chain can be taken through finite bases: its construction only splits a remaining mass so as to reach a prescribed entropy, which can be done with finitely many atoms as in Section~\ref{sec:descent} (cf.\ the proof of \cite[Th.~4.3]{Seward}). It suffices to treat one link. Put $\vartheta=p^\Gamma(P)=q^\Gamma(P)$; then $0<\vartheta<1$, as constant words are not in $P$. The word $\gamma\mapsto x_{g\gamma}$ of a left coset $g\Gamma$ is defined up to translation by $\Gamma$, and the coset is \emph{visible} if this word is in $P$. Retain the visible words and mask the other cosets; this is the marker process. Given it, the words on the masked cosets are independent, with the laws $\bar p,\bar q$ of $p^\Gamma,q^\Gamma$ conditioned on the complement of $P$. These laws are $\Gamma$-invariant, so they do not depend on the site from which a word is read, and they have equal entropy by the chain rule $|\Gamma|H(p)=h_2(\vartheta)+\vartheta H(p^\Gamma|P)+(1-\vartheta)H(\bar p)$. A fixed representative of each visible word orbit distinguishes one site per visible coset, from which this representative is read. Requiring this site at the root and visibility of $n$ other cosets $gf_i\Gamma$, distinct from each other and from $g\Gamma$, gives free sparse fields of probability $\vartheta^{n+1}/|\Gamma|$, since the distinguished sites have independent uniform orientations given the visible orbit types. Frame each masked coset at its least site in the resulting order, and read its word from there. A finite edit changes only finitely many frames, and reframing preserves word weight. Balance the counts of the visible word orbits. This balances the number of masked cosets and cancels every visible weight in the product test. Apply Theorem~\ref{th:main}, for $\bar p,\bar q$, to the single row of masked words. The image words are again outside $P$, so the marker process is kept. Compose along the chain.

In all cases the Cartan-preserving conjugacy follows by passing to the relation algebras as in Section~\ref{sec:von-neumann}.

\subsection*{Extensions to finite-index overgroups}
For a map between product spaces with different index sets, finitary means that each output coordinate is determined almost surely by finitely many input coordinates. In the rest of this section a subgroup is denoted $G_0\le G$, the letter $H$ being kept for the entropy. Corollary~\ref{cor:roots} is derived from Theorem~\ref{th:amenable}, including its finitarity, for which we gave only a sketch; given that theorem its proof is complete.

Let $[G:G_0]=m<\infty$ and write $G=\bigsqcup_{i=1}^mG_0t_i$. Left translation by $G_0$ preserves each coset $G_0t_i$, so no normality assumption is needed. The \emph{blocking} map $x\mapsto((x_{gt_1},\ldots,x_{gt_m}))_{g\in G_0}$ is a $G_0$-equivariant isomorphism of $(B^G,q^G)$ onto $((B^m)^{G_0},(q^{\otimes m})^{G_0})$. It carries $\Rr_q^G$ onto $\Rr_{q^{\otimes m}}^{G_0}$: a finite set of sites lies in a finite set of blocks, and the product of the block weights is the product of the letter weights, even for changes meeting several cosets. Hence
\begin{equation}\label{amb:block}
 (R_q^G,D_q^G,\sigma_q^G|_{G_0})\simeq(R_{q^{\otimes m}}^{G_0},D_{q^{\otimes m}}^{G_0},\sigma_{q^{\otimes m}}^{G_0}),\qquad H(q^{\otimes m})=mH(q).
\end{equation}

\begin{corollary}\label{cor:roots}
Let $G_0$ be countably infinite and amenable, and let $G_0\le G$ have finite index $m$. The action $\sigma_p^{G_0}$ on $R_p^{G_0}$ extends to an action of $G$ conjugate to $\sigma_q^{G}$ if and only if
\[
                         H(p)=mH(q).
\]
The extension can be chosen to preserve $D_p^{G_0}$, with each element acting finitarily in both directions on its spectrum. Any two extensions of Connes--St{\o}rmer Bernoulli type, i.e., conjugate to $\sigma_q^G$ and $\sigma_{q'}^G$ for finite bases $q,q'$, are conjugate by an automorphism commuting with $\sigma_p^{G_0}$.
\end{corollary}
\begin{proof}
If $\widetilde\sigma$ is an extension conjugate to $\sigma_q^G$, then by \eqref{amb:block} the actions $\sigma_p^{G_0}$ and $\sigma_{q^{\otimes m}}^{G_0}$ of $G_0$ are conjugate. Kawahigashi's entropy for actions of countable amenable groups is a conjugacy invariant, equal to the entropy of the base for a Connes--St{\o}rmer action \cite[Prop.~15]{Kawahigashi}. Thus $H(p)=H(q^{\otimes m})=mH(q)$.

Conversely, if $H(p)=mH(q)$, Theorem~\ref{th:amenable} for $G_0$ and the bases $q^{\otimes m}$, $p$, composed with the blocking map, gives an isomorphism $\Phi:(R_q^G,D_q^G)\to(R_p^{G_0},D_p^{G_0})$ with $\Phi\sigma_q^G(g)\Phi^{-1}=\sigma_p^{G_0}(g)$ for $g\in G_0$. Put $\widetilde\sigma_g=\Phi\sigma_q^{G}(g)\Phi^{-1}$, $g\in G$. On the spectrum of $D_p^{G_0}$ it is the composition of two finitary recodings with the permutation of the coordinates of $B^G$ by $g$, hence finitary; its inverse is $\widetilde\sigma_{g^{-1}}$.

Finally let $\widetilde\sigma,\widetilde\sigma'$ be extensions with $\Psi\widetilde\sigma_g\Psi^{-1}=\sigma_q^G(g)$ and $\Psi'\widetilde\sigma'_g\Psi'^{-1}=\sigma_{q'}^G(g)$, $g\in G$. By the first part $H(q)=H(q')=H(p)/m$. Since $G$ is amenable, Theorem~\ref{th:amenable} gives an isomorphism $\Upsilon$ conjugating $\sigma_q^G$ to $\sigma_{q'}^G$. Then $\Theta=\Psi'^{-1}\Upsilon\Psi$ satisfies $\Theta\widetilde\sigma_g\Theta^{-1}=\widetilde\sigma'_g$ for $g\in G$, so it commutes with the common restriction $\sigma_p^{G_0}$.
\end{proof}

For $G_0=\Z\le m^{-1}\Z$ this gives $m$-th roots of $\theta_p$. In this case Theorem~\ref{th:amenable} is not needed, and the roots can be chosen compatibly.

\begin{corollary}[Roots of $\theta_p$]\label{amb:roots}
Let $p$ be a finite base with at least two letters.
\begin{enumerate}
\item[$1^\circ$] For every $m\ge2$ there is an automorphism $\rho$ of $R_p$ with $\rho^m=\theta_p$ and $\rho(D_p)=D_p$, such that $(R_p,D_p,\rho)\simeq(R_q,D_q,\theta_q)$ for every finite base $q$ with $H(q)=H(p)/m$.
\item[$2^\circ$] There is an action $\sigma$ of $\Q$ on $R_p$, leaving $D_p$ invariant, with $\sigma_1=\theta_p$, such that $(R_p,D_p,\sigma_{1/n!})\simeq(R_q,D_q,\theta_q)$ for every $n\ge1$ and every finite base $q$ with $H(q)=H(p)/n!$.
\end{enumerate}
All these automorphisms act finitarily in both directions on the spectrum of $D_p$.
\end{corollary}
\begin{proof}
$1^\circ$. As shown in Section~\ref{sec:descent}, there is a finite base $q$ with $H(q)=H(p)/m$. Grouping the coordinates $mi,\ldots,mi+m-1$ at $i$ identifies $(R_q,D_q,\theta_q^m)$ with $(R_{q^{\otimes m}},D_{q^{\otimes m}},\theta_{q^{\otimes m}})$, as in \eqref{amb:block}. Since $H(q^{\otimes m})=H(p)$, Theorem~\ref{th:main} gives an isomorphism $\Phi:(R_q,D_q)\to(R_p,D_p)$, finitary in both directions on the spectra, with $\Phi\theta_q^m\Phi^{-1}=\theta_p$. Put $\rho=\Phi\theta_q\Phi^{-1}$. By Theorem~\ref{th:main} again, any other base of the same entropy as $q$ gives a triple isomorphic to $(R_q,D_q,\theta_q)$.

$2^\circ$. Put $q_1=p$, $\Phi_1={\rm id}$, and choose finite bases $q_n$ with $H(q_n)=H(p)/n!$. Given an isomorphism $\Phi_n:(R_{q_n},D_{q_n})\to(R_p,D_p)$, the proof of $1^\circ$ for $q_n$ and $m=n+1$ gives an isomorphism $\Phi:(R_{q_{n+1}},D_{q_{n+1}})\to(R_{q_n},D_{q_n})$ with $\Phi\theta_{q_{n+1}}^{\,n+1}\Phi^{-1}=\theta_{q_n}$. Put $\Phi_{n+1}=\Phi_n\Phi$. Then the automorphisms $\rho_n=\Phi_n\theta_{q_n}\Phi_n^{-1}$ of $R_p$ satisfy $\rho_1=\theta_p$ and $\rho_{n+1}^{\,n+1}=\rho_n$. So $\sigma_{k/n!}=\rho_n^k$, $k\in\Z$, is well defined and gives the desired action of $\Q=\bigcup_n(n!)^{-1}\Z$.
\end{proof}

\end{document}